\documentclass[11pt,a4paper]{article}

\usepackage{amsmath}
\usepackage{amssymb}
\usepackage{amsthm}
\usepackage{mathtools}
\usepackage{mathrsfs}
\usepackage[a4paper,margin=1in]{geometry}

\usepackage[T1]{fontenc}
\usepackage{lmodern}
\usepackage{microtype}

\usepackage[hidelinks]{hyperref}

\hypersetup{
    pdftitle={On the Index Problem for Admissible ell\string_p Balls},
    pdfsubject={Lower bounds and composite indices for admissible ell\string_p balls},
    pdfkeywords={Geometry of numbers, lattice indices, cyclic extensions}
}

\newtheorem{theorem}{Theorem}[section]
\newtheorem{lemma}[theorem]{Lemma}
\newtheorem{proposition}[theorem]{Proposition}
\newtheorem{corollary}[theorem]{Corollary}

\theoremstyle{definition}

\theoremstyle{remark}

\begin{document}

\title{On the Index Problem for Admissible $\ell_p$ Balls}

\author{
Shaoang WANG$^{1}$, Yuqin ZHANG$^{*2}$\\[4pt]
$^{1}$Center for Applied Mathematics, Tianjin University,\\
Tianjin 300072, China\\[4pt]$^{2}$School of Mathematics, Tianjin University, Tianjin 300354, China\\
$^{*}$Corresponding author.\\
E-mail: yuqinzhang@tju.edu.cn; forerunner@tju.edu.cn
}
\date{}

\maketitle

\begin{abstract}
For fixed real $p\geq1$, let $M_p(n)$ be the largest index of a
sublattice generated by $n$ independent vectors whose associated
closed $\ell_p$ ball contains no lattice points other than the
origin and the signed generators.
The ordered count of Cusick and Wolfskill and the prime number
theorem give a leading term four times that of their general
lower bound. By estimating intersections of adjacent corner
regions in the full set of coordinatewise nonzero residues, we obtain,
as $n\to\infty$,
\[
M_p(n)\geq U_{p,n}
\left[
1+K_p n^{1/p}\rho_p^n
+o\left(n^{1/p}\rho_p^n\right)
\right],
\]
where
\[
U_{p,n}
=
\frac{2^{1-n}\Gamma(1+n/p)}
{\Gamma(1+1/p)^n},
\qquad
\rho_p=(1-2^{-p})^{1/p},
\]
and
\[
K_p
=
\frac{2^{p-1}(1-2^{-p})^{1-1/p}}
{p^{1/p}\Gamma(1+1/p)}.
\]
For $p=1$, Moshchevitin's exact count and a short-interval
prime theorem already give this correction. The geometric argument
yields its coefficient and rate of decay for every fixed $p>1$.

For prescribed indices, we extend Moshchevitin's octahedron
criterion to $\ell_p$ balls. Counting primitive residues at
each reduced denominator gives a sharper sufficient condition
for cyclic extensions, including the contribution of the
self-paired multiplier for even indices. For a fixed index,
its smallest prime divisor determines the leading term of
the resulting bound on the proportion of excluded candidates.
\end{abstract}

\medskip

\noindent\textbf{Keywords.}
Admissible $\ell_p$ balls;
lattice indices;
geometry of numbers;
overlap estimates;
composite indices.

\medskip

\noindent\textbf{2020 Mathematics Subject Classification.}
Primary 11H06; Secondary 11H50, 52C07.

\medskip

\section{Introduction}
\label{sec:introduction}

Let $n\geq2$ be an integer, let $p\geq1$ be
a real number, and let $\Lambda$ be a full-rank
lattice in $\mathbb R^n$.
For linearly independent vectors
$P_1,\ldots,P_n\in\Lambda$, define the convex body
\begin{equation}\label{eq:intro-body}
O_p(P_1,\ldots,P_n)
=
\left\{
\sum_{j=1}^n x_jP_j
\;\middle|\;
(x_1,\ldots,x_n)\in\mathbb R^n,\quad
\sum_{j=1}^n|x_j|^p\leq1
\right\}.
\end{equation}
We say that $O_p(P_1,\ldots,P_n)$ is admissible
with respect to $\Lambda$ if
\[
O_p(P_1,\ldots,P_n)\cap\Lambda
=
\{0,\pm P_1,\ldots,\pm P_n\}.
\]

Let
\[
\Lambda_0=\sum_{j=1}^n\mathbb ZP_j.
\]
The index of $\Lambda_0$ in $\Lambda$ is
$I=[\Lambda:\Lambda_0]$.
We define the maximal admissible index by
\[
M_p(n)
=
\max_{\substack{
\Lambda,\ P_1,\ldots,P_n\\
O_p(P_1,\ldots,P_n)\text{ admissible}
}}
[\Lambda:\Lambda_0],
\]
where the maximum is taken over all full-rank
lattices $\Lambda$ and all linearly independent
vectors $P_1,\ldots,P_n\in\Lambda$ satisfying
the admissibility condition.
For $p=1$, the body
$O_1(P_1,\ldots,P_n)$ is the crosspolytope
with vertices $\pm P_1,\ldots,\pm P_n$,
and the problem reduces to the classical
lattice octahedron problem.

Applying the nonsingular linear transformation
$T$ determined by $T(P_j)=e_j$, where
$e_1,\ldots,e_n$ are the standard basis vectors,
we may put the problem in a standard form.
Write
\[
B_p^n
=
\left\{
x=(x_1,\ldots,x_n)\in\mathbb R^n
\;\middle|\;
\sum_{j=1}^n|x_j|^p\leq1
\right\}.
\]
Then $\Gamma=T\Lambda$ is a full-rank lattice
containing $\mathbb Z^n$, and the admissibility
condition becomes
\[
B_p^n\cap\Gamma
=
\{0,\pm e_1,\ldots,\pm e_n\}.
\]
Moreover,
\[
[\Lambda:\Lambda_0]
=
[\Gamma:\mathbb Z^n]
=
(\det\Gamma)^{-1},
\]
where $\det\Gamma$ denotes the covolume of
$\Gamma$.
Thus the maximal-index problem is equivalent
to minimizing the determinant of $\Gamma$
among all lattices containing $\mathbb Z^n$
and satisfying the above admissibility condition.

The lattice octahedron problem has a long
history.
Minkowski settled the cases $n=2$ and $n=3$,
and his convex body theorem gives a general
upper bound for the index
\cite{Minkowski1904,CusickWolfskill1988}.
Mordell~\cite{Mordell1960} and Bantegnie~\cite{Bantegnie1968}
studied low-dimensional cases. Boundary conventions matter in
comparing such results. For $p=1$, our convention is the
\emph{free} admissibility of Wang, Xiang and Zhang~\cite{WXZ2026},
who also study the problem in which only nonzero interior
lattice points are forbidden.
In higher dimensions, a complete determination
of the possible indices becomes considerably
more difficult, making the asymptotic behaviour
of the maximal index a natural object of study.

The lattice octahedron problem is also connected
with the determination of fundamental units
in totally real number fields.
Cusick~\cite{Cusick1984} used successive minima
of the function
$T(\varepsilon)=\operatorname{Tr}(\varepsilon^2)$
on the unit group to find fundamental units
in totally real cubic fields, and obtained
a related result for totally real quartic fields.
As observed by Cusick and Wolfskill
\cite{CusickWolfskill1988}, this approach
is related to the admissibility condition
in the lattice octahedron problem.
Lettl~\cite{Lettl1985} established a general
lattice-theoretic principle underlying this
approach, using strictly convex functions
to find lattice vectors that extend to
a basis of a given lattice.

We first recall the classical upper bounds.
Let
\[
V_{p,n}
=
\frac{\Gamma(1+1/p)^n}{\Gamma(1+n/p)}
\]
denote the volume of the portion of $B_p^n$
contained in the nonnegative orthant.
Since
\[
\operatorname{vol}(B_p^n)=2^nV_{p,n},
\]
Minkowski's convex body theorem yields
\begin{equation}\label{eq:intro-minkowski}
M_p(n)
\leq
\frac{1}{V_{p,n}}
=
\frac{\Gamma(1+n/p)}
{\Gamma(1+1/p)^n}.
\end{equation}
Indeed, for $0<r<1$, the contracted body
$rB_p^n$ contains no nonzero point of an
admissible lattice $\Gamma$.
Applying Minkowski's theorem to $rB_p^n$
and letting $r\to1^-$ gives
$\det\Gamma\geq V_{p,n}$.
The standard lattice itself is admissible. Thus the set of
indices is a nonempty set of positive integers bounded above
by $1/V_{p,n}$, so its maximum exists.
In particular, $M_1(n)\leq n!$.

Stronger upper bounds follow from the classical
estimates for sums of powers of linear forms
due to Blichfeldt, Hlawka, and Rankin
\cite{Blichfeldt1936,Hlawka1948,RankinI,RankinIII}.
For every fixed $p\geq1$, these results imply
\begin{equation}\label{eq:intro-upper}
\limsup_{n\to\infty}
\frac{M_p(n)^{1/n}}{n^{1/p}}
\leq
\begin{cases}
\displaystyle
\frac{1}{
(3/2)^{1/p-1/2}\sqrt{\pi e}},
&1\leq p<2,\\[8pt]
\displaystyle
\frac{1}{
(2pe)^{1/p}\Gamma(1+1/p)},
&p\geq2.
\end{cases}
\end{equation}
The two expressions agree at $p=2$.
Rankin also obtained stronger estimates
for certain values of $p$ near $1$.
In particular, his result
\cite[pp.~847--848, equations~(13), (16)
and (19)]{RankinIII}
implies that
\[
M_1(n)
\leq
n!(C_{\mathrm R}+o(1))^n,
\]
where
$C_{\mathrm R}=0.7428391068\ldots$
is obtained by taking $\delta=0.6455$
in Rankin's asymptotic formula.

We now turn to lower bounds.
Cusick and Wolfskill~\cite{CusickWolfskill1988}
developed a counting method based on residue
classes modulo an odd prime.
Their approach considers cyclic extensions
of $\mathbb Z^n$ and characterizes admissibility
in terms of inequalities involving modular
residues.
By estimating the number of candidate vectors
excluded by these inequalities, they established
the existence of admissible lattices with
large indices.
More precisely, they proved that, for every
fixed real number $p\geq1$ and all sufficiently
large $n$,
\begin{equation}\label{eq:intro-cw}
M_p(n)
\geq
\frac{1}{2^{n+1}V_{p,n}}
=
\frac{\Gamma(1+n/p)}
{2^{n+1}\Gamma(1+1/p)^n}.
\end{equation}
For the special case $p=1$, they also obtained
the stronger bound
\[
M_1(n)\geq\frac{n!}{2^n},
\qquad n\geq2.
\]
For $n\leq4$, this inequality follows from
the known low-dimensional results, whereas
the case $n\geq5$ is the nontrivial part
of their theorem.

The lower bound for the octahedron problem
was subsequently improved by
Moshchevitin~\cite[p.~32, Theorem and
Corollary~1]{Mosh1993}.
He proved that, for every fixed
$\varepsilon>0$ and all sufficiently large $n$,
\begin{equation}\label{eq:intro-mosh}
M_1(n)
\geq
\frac{n!}{2^{n-1}}
\left(1+(2+\varepsilon)^{-n}\right).
\end{equation}
This doubles the leading term of the special
$p=1$ lower bound of Cusick and Wolfskill
and also provides a positive exponentially
small correction.

In a subsequent work,
Moshchevitin~\cite[Russian ed., pp.~559--560,
Section~2.A(2)]{Mosh1995} stated
a sufficient counting condition for a
composite integer to occur as the index
of an admissible octahedron with cyclic
quotient.
The condition appears in a brief survey
in that paper, but no proof is given there.
We return to this criterion in
Section~\ref{sec:composite-indices}.

Our first result improves the general lower
bound of Cusick and Wolfskill by retaining
the exact cardinality of their candidate set
with strictly increasing coordinates and
using the prime number theorem in place
of Bertrand's postulate.

Put
\begin{equation}\label{eq:intro-U}
U_{p,n}
=
\frac{2^{1-n}}{V_{p,n}}
=
\frac{2^{1-n}\Gamma(1+n/p)}
{\Gamma(1+1/p)^n}.
\end{equation}
We prove that, for every fixed real number
$p\geq1$,
\begin{equation}\label{eq:intro-leading}
M_p(n)
\geq
(1-o(1))U_{p,n}
\qquad (n\to\infty).
\end{equation}

Compared with the general lower bound
\eqref{eq:intro-cw} of Cusick and Wolfskill,
this improves the leading asymptotic scale
by a factor of $4$.
For $p=1$, however, Cusick and Wolfskill
had already obtained the stronger special
bound $n!/2^n$.
Since $U_{1,n}=n!/2^{n-1}$, our leading
asymptotic scale improves this special bound
by a factor of $2$.
Moshchevitin's estimate \eqref{eq:intro-mosh},
on the other hand, already attains the same
leading scale $U_{1,n}$.
Thus, the factor-four improvement concerns
the general $\ell_p$ lower bound and should
not be interpreted as an improvement over
Moshchevitin's leading term in the octahedron
case.

We next refine this lower bound by estimating
the overlaps among the geometric regions
associated with bad residue classes.
The leading contribution to the correction
term comes from intersections of regions
corresponding to adjacent vertices of the
unit cube.

For each fixed $p\geq1$, define
\[
\rho_p=(1-2^{-p})^{1/p}
\]
and
\[
K_p
=
\frac{2^{p-1}(1-2^{-p})^{1-1/p}}
{p^{1/p}\Gamma(1+1/p)}.
\]
Our main result gives the following
refined lower bound:
\begin{equation}\label{eq:intro-main}
M_p(n)
\geq
U_{p,n}
\left[
1+K_p n^{1/p}\rho_p^n
+o(n^{1/p}\rho_p^n)
\right]
\qquad (n\to\infty).
\end{equation}
Unless otherwise stated, all asymptotic
estimates in this paper are taken as
$n\to\infty$, with $p\geq1$ fixed.

The proof of \eqref{eq:intro-main} is based
on an asymptotic evaluation of the
intersection volume of two corner regions
associated with adjacent vertices of the
unit cube.
We show that the total contributions of
nonadjacent-pair intersections and triple
intersections are of smaller order than
the leading correction term.
We also establish lattice-point estimates
whose discretization errors are negligible
at the scale of this correction.
Using the first three terms of the
Bonferroni inequalities, we then obtain
the required upper bound for the number
of bad residue vectors.

Combining this estimate with the short-interval
prime result of Baker, Harman, and Pintz
\cite{BHP2001}, we obtain
\eqref{eq:intro-main}.

The case $p=1$ deserves a separate comparison.
We have
\[
\rho_1=\frac12,
\qquad
K_1=1,
\qquad
U_{1,n}=\frac{n!}{2^{n-1}}.
\]
Consequently, \eqref{eq:intro-main} yields
\begin{equation}\label{eq:intro-p1}
M_1(n)
\geq
\frac{n!}{2^{n-1}}
\left[
1+\frac{n}{2^n}
+o\left(\frac{n}{2^n}\right)
\right].
\end{equation}
For every fixed $\varepsilon>0$,
\[
(2+\varepsilon)^{-n}
=
o\left(\frac{n}{2^n}\right).
\]
Thus, the correction term in
\eqref{eq:intro-p1} is asymptotically
larger than the correction explicitly
stated in Moshchevitin's lower bound
\eqref{eq:intro-mosh}.

However, Moshchevitin~\cite[p.~30,
Lemma~1]{Mosh1993}
also established an exact counting identity
for the corresponding bad residue vectors.
As discussed in the remark following
Theorem~\ref{thm:overlap-main},
this identity, together with a suitable
short-prime-interval estimate, already
yields a lower bound with the same
first correction term as
\eqref{eq:intro-p1}.

The preceding lower-bound results are
obtained by selecting suitable prime indices.
For composite indices, multiplication by
a nonzero residue need not be invertible.
The corresponding bad sets must therefore
be classified according to the greatest
common divisors of the multipliers and the
modulus.
We now describe the resulting sufficient
conditions.

For an integer $u\geq2$, define
\[
T_n(u)
=
\left\{
a=(a_1,\ldots,a_n)\in\{1,\ldots,u\}^n:
\gcd(a_1,\ldots,a_n,u)=1
\right\}.
\]
Here $u$ represents the zero residue class
modulo $u$.
By M\"obius inversion,
\[
J_n(u):=|T_n(u)|
=
u^n\prod_{\ell\mid u}(1-\ell^{-n}),
\]
where the product runs over the distinct
prime divisors of $u$.
Thus $J_n(u)$ is the Jordan totient function
of order $n$.

For $d\geq1$, let
\[
L_{p,n}(d)
=
\#\left\{
z\in\mathbb Z^n:
\sum_{j=1}^n|z_j|^p\leq d^p
\right\},
\]
and put
\[
S_{p,n}(u)
=
\sum_{\substack{d\mid u\\d>1}}
\varphi(d)
\left(\frac ud\right)^n
L_{p,n}(d).
\]
When $p=1$, the condition stated by
Moshchevitin~\cite{Mosh1995}, after
reindexing its divisor sum, is precisely
\[
S_{1,n}(u)<2J_n(u).
\]

We prove that, for every $n\geq2$,
$p\geq1$, and $u\geq2$, the condition
\begin{equation}\label{eq:intro-mosh-general}
S_{p,n}(u)<2J_n(u)
\end{equation}
is sufficient for the existence of an
admissible cyclic extension lattice
of index exactly $u$.
This extends Moshchevitin's criterion
from the octahedron to general $\ell_p$ balls.

We obtain a further improvement when $u$
is even.
Put
\[
D_{p,n}=\min\{n,\lfloor 2^p\rfloor\}.
\]
Define
\[
A_{p,n}(u)
=
\begin{cases}
0,&2\nmid u,\\[1mm]
\displaystyle
\left(\frac u2\right)^nL_{p,n}(2),
&2\mid u,
\end{cases}
\]
and
\[
E_{p,n}(u)
=
\begin{cases}
0,&2\nmid u,\\[1mm]
\displaystyle
\frac{J_n(u)}{2^n-1}
\sum_{m=1}^{D_{p,n}}\binom nm,
&2\mid u.
\end{cases}
\]

For even $u$, $A_{p,n}(u)$ is the contribution
of the reduced denominator $d=2$ to
$S_{p,n}(u)$, while $E_{p,n}(u)$ is
the exact cardinality of the bad set
corresponding to the self-paired
multiplier $k=u/2$.
For odd $u$, both quantities are zero
by definition.

We prove that
\begin{equation}\label{eq:intro-even-refined}
S_{p,n}(u)-A_{p,n}(u)+2E_{p,n}(u)
<2J_n(u)
\end{equation}
is also sufficient for the existence
of an admissible cyclic extension lattice
of index exactly $u$.
For even $u$, the normalized expression
associated with the left-hand side of
\eqref{eq:intro-even-refined} is strictly
smaller than the corresponding expression
in the extended Moshchevitin condition
\eqref{eq:intro-mosh-general}.
Moreover, for even $u$, the difference
between the left-hand sides of the original
and refined criteria satisfies
\[
A_{p,n}(u)-2E_{p,n}(u)
\geq
\left(\frac u2\right)^n(n^2+n+1).
\]
For even $u$, the exact relative size of
the self-paired bad set is
\[
\frac{E_{p,n}(u)}{J_n(u)}
=
\frac{\displaystyle
\sum_{m=1}^{D_{p,n}}\binom nm}
{2^n-1}.
\]
For fixed $p$, this proportion is
\[
O_p\left(n^{\lfloor2^p\rfloor}2^{-n}\right)
\]
as $n\to\infty$, uniformly over all even
integers $u\geq2$.

A further refinement is obtained by counting
primitive residue vectors exactly.
For each integer $d\geq1$, put
\[
\mathcal Q_d
=
\mathbb Z^n\cap
\left(-\frac d2,\frac d2\right]^n.
\]
For each integer $d\geq2$, define
\[
R_{p,n}^{*}(d)
=
\#\left\{
z\in\mathcal Q_d:
\gcd(z_1,\ldots,z_n,d)=1,\quad
\sum_{j=1}^n|z_j|^p\leq d^p
\right\}.
\]

For each integer $d\geq2$, put
\[
c(d)
=
\begin{cases}
1,&d=2,\\[1mm]
\varphi(d)/2,&d>2.
\end{cases}
\]
Define

\begin{equation}\label{eq:intro-composite-C}
\mathcal C_{p,n}(u)
=
\sum_{\substack{d\mid u\\d>1}}
c(d)\frac{R_{p,n}^{*}(d)}{J_n(d)}.
\end{equation}

Our main result on composite indices states
that
\begin{equation}\label{eq:intro-composite}
\mathcal C_{p,n}(u)<1
\end{equation}
is sufficient for the existence of an
admissible cyclic extension lattice
of index exactly $u$.
This condition is obtained by pairing
the multipliers $k$ and $u-k$ and using
the exact cardinality of the corresponding
bad sets.

Furthermore, we establish the comparison
\begin{equation}\label{eq:intro-composite-hierarchy}
\mathcal C_{p,n}(u)
\leq
\frac{S_{p,n}(u)-A_{p,n}(u)+2E_{p,n}(u)}
{2J_n(u)}
\leq
\frac{S_{p,n}(u)}{2J_n(u)}.
\end{equation}

The first inequality is strict whenever
$u>2$, whereas the second is an equality
for odd $u$ and is strict for even $u$.
Consequently, the left-hand expression in
\eqref{eq:intro-composite-hierarchy} is
strictly smaller than the right-hand
expression for every $u\geq2$.
It is strictly smaller than the middle
expression for $u>2$, while the two
expressions coincide when $u=2$.
Table~\ref{tab:composite-criterion-examples}
provides examples in which these numerical
improvements change the outcome of the
corresponding sufficient-condition tests.

We also obtain asymptotic formulas for the
primitive residue counts when the reduced
denominator is fixed.
In particular, let $p\geq1$ and $u\geq2$
be fixed, and let $\ell_0$ be the smallest
prime divisor of $u$.
Put
\[
D_0=\lfloor\ell_0^p\rfloor,
\qquad
s_d=
\begin{cases}
1,&d=2,\\
2,&d\geq3,
\end{cases}
\]
where $d\geq2$ is an integer.
Then the normalized counting expression
satisfies

\[
\mathcal C_{p,n}(u)
\sim
c(\ell_0)
\frac{s_{\ell_0}^{D_0}}{D_0!}
\frac{n^{D_0}}{\ell_0^n}
\qquad (n\to\infty).
\]
In particular, for every fixed real
$p\geq1$ and every fixed integer $u\geq2$,
the condition \eqref{eq:intro-composite}
holds for all sufficiently large $n$.
Thus an admissible cyclic extension
lattice of index $u$ exists in all
sufficiently large dimensions.

Section~\ref{sec:cyclic} gives the residue criterion.
Sections~\ref{sec:prime} and~\ref{sec:overlap} treat prime indices,
first with ordered candidates and then with all coordinatewise
nonzero residues. Section~\ref{sec:composite-indices} treats
prescribed indices. Section~\ref{sec:conclusion} compares the
bounds and formulates two further questions.

\section{Cyclic Extension Lattices and
Admissibility Criteria}
\label{sec:cyclic}

In this section, we introduce the notation
for cyclic extension lattices and establish
the admissibility criteria used in the
subsequent counting arguments.
Recall that, for $p\geq1$, the unit
$\ell_p$ ball is
\[
B_p^n
=
\left\{
x=(x_1,\ldots,x_n)\in\mathbb R^n
\;\middle|\;
\sum_{j=1}^n|x_j|^p\leq1
\right\}.
\]
As explained in Section~\ref{sec:introduction},
the maximal-index problem can be formulated
in terms of full-rank lattices
$\Gamma\supseteq\mathbb Z^n$ satisfying
\[
B_p^n\cap\Gamma
=
\{0,\pm e_1,\ldots,\pm e_n\}.
\]
To obtain lower bounds for $M_p(n)$,
we shall construct admissible lattices
within the class of cyclic extensions
of $\mathbb Z^n$.

Let $q\geq2$ be an integer and let
$a=(a_1,\ldots,a_n)\in\mathbb Z^n$.
Define the cyclic extension lattice
\begin{equation}\label{eq:cyclic-extension}
\Lambda_a(q)
=
\left\{
z+\frac{k}{q}a
\;\middle|\;
z\in\mathbb Z^n,\ k\in\mathbb Z
\right\}.
\end{equation}
The quotient group
$\Lambda_a(q)/\mathbb Z^n$ is cyclic,
generated by $a/q+\mathbb Z^n$.
The order of this element is
\[
\frac{q}{\gcd(a_1,\ldots,a_n,q)}.
\]
Consequently,
\begin{equation}\label{eq:cyclic-index}
[\Lambda_a(q):\mathbb Z^n]=q
\end{equation}
if and only if
\[
\gcd(a_1,\ldots,a_n,q)=1.
\]

For a real number $x$ and an integer $m$,
we write
\[
\|x\|
=
\min_{r\in\mathbb Z}|x-r|,
\qquad
\|m\|_q
=
\min_{r\in\mathbb Z}|m-rq|.
\]

Thus $\|x\|$ denotes the distance from $x$
to the nearest integer, while $\|m\|_q$
denotes the distance from $m$ to $q\mathbb Z$.

In particular,
\begin{equation}\label{eq:residue-relation}
\left\|\frac{m}{q}\right\|
=
\frac{1}{q}
\min_{r\in\mathbb Z}|m-rq|
=
\frac{\|m\|_q}{q}.
\end{equation}

The admissibility of $B_p^n$ with respect
to $\Lambda_a(q)$ can be characterized by
a finite collection of inequalities involving
residues modulo $q$.
We recall the exceptional-vector criterion of Cusick and
Wolfskill~\cite[pp.~208--210 and p.~212, (6)]{CusickWolfskill1988}
and give the argument for arbitrary moduli.

\begin{lemma}[Admissibility criterion modulo $q$]
\label{lem:admissibility-mod-q}
Let $p\geq1$ and $q\geq2$, and suppose that
$a=(a_1,\ldots,a_n)\in\mathbb Z^n$ satisfies
\[
\gcd(a_1,\ldots,a_n,q)=1.
\]
Then $B_p^n$ is admissible with respect to
$\Lambda_a(q)$ if and only if
\begin{equation}\label{eq:admissibility-residue}
\sum_{j=1}^n\|ka_j\|_q^p>q^p,
\qquad 1\leq k\leq q-1.
\end{equation}
\end{lemma}

\begin{proof}
Primitivity makes the $q$ cosets $ka/q+\mathbb Z^n$,
$0\leq k<q$, distinct. The zero coset contributes exactly the
origin and the vectors $\pm e_j$ to $B_p^n$. In each other coset,
minimizing each coordinate separately gives
\[
 \min_{z\in\mathbb Z^n}\sum_{j=1}^n|z_j+ka_j/q|^p
 =q^{-p}\sum_{j=1}^n\|ka_j\|_q^p.
\]
Either choice at a tie gives the same minimum.
Every point in such a coset lies outside $\mathbb Z^n$.
Thus even equality to $1$ gives a forbidden point of the closed
ball. This proves both implications.
\end{proof}

To obtain existence results for prime indices,
we now assume that $q$ is an odd prime.
Since
\[
\|(q-k)a_j\|_q=\|ka_j\|_q,
\]
the inequalities in
\eqref{eq:admissibility-residue}
are symmetric under the transformation
$k\mapsto q-k$.
Thus, under the condition
$\gcd(a_1,\ldots,a_n,q)=1$,
Lemma~\ref{lem:admissibility-mod-q} shows that
$B_p^n$ is admissible with respect to
$\Lambda_a(q)$ if and only if
\[
\sum_{j=1}^n\|ka_j\|_q^p>q^p,
\qquad
1\leq k\leq\frac{q-1}{2}.
\]
Put
\[
C_q=\{1,\ldots,q-1\}^n.
\]
We restrict our search to vectors in $C_q$.
Since $q$ is prime, every $a\in C_q$ satisfies
\[
\gcd(a_1,\ldots,a_n,q)=1.
\]
Moreover, for each $1\leq k\leq q-1$,
the residue vector $ka\pmod q$, represented
coordinatewise in $\{1,\ldots,q-1\}$,
also belongs to $C_q$.

Define the set of bad residue vectors by
\begin{equation}
\mathcal B_{p,n}(q)
=
\left\{
b=(b_1,\ldots,b_n)\in C_q:
\sum_{j=1}^n\|b_j\|_q^p\leq q^p
\right\}.
\end{equation}
Let
\[
N_{p,n}(q)=|\mathcal B_{p,n}(q)|.
\]

For $a\in C_q$,
Lemma~\ref{lem:admissibility-mod-q}
and the symmetry between $k$ and $q-k$
show that $B_p^n$ is admissible with respect
to $\Lambda_a(q)$ if and only if
\[
ka\pmod q\notin\mathcal B_{p,n}(q),
\qquad
1\leq k\leq\frac{q-1}{2}.
\]
In this case, the lattice $\Lambda_a(q)$
has index exactly $q$.

The following counting principle is based on
the method of Cusick and Wolfskill
\cite{CusickWolfskill1988}.
For the octahedron case $p=1$, a related
averaging argument also appears in
Moshchevitin \cite{Mosh1993}.

\begin{lemma}[A sufficient condition for prime indices]
\label{lem:prime-index-existence}
Let $p\geq1$ and let $q$ be an odd prime.
If
\begin{equation}\label{eq:prime-index-condition}
N_{p,n}(q)<2(q-1)^{n-1},
\end{equation}
then there exists an admissible cyclic extension
lattice of index exactly $q$.
\end{lemma}

\begin{proof}
Suppose, to the contrary, that for every
$a\in C_q$ there exists an integer
\[
1\leq k\leq\frac{q-1}{2}
\]
such that
\[
ka\pmod q\in\mathcal B_{p,n}(q).
\]
Let
\[
\mathcal P=
\left\{
(a,k):
a\in C_q,\ 
1\leq k\leq\frac{q-1}{2},\
ka\pmod q\in\mathcal B_{p,n}(q)
\right\}.
\]
By our assumption, every $a\in C_q$
occurs in at least one such pair.
Therefore,
\begin{equation}\label{eq:bad-pair-lower-bound}
|\mathcal P|\geq |C_q|=(q-1)^n.
\end{equation}

On the other hand, for each fixed
$1\leq k\leq(q-1)/2$, the primality of $q$
implies that the map
\[
a\longmapsto ka\pmod q
\]
is a permutation of $C_q$.
Hence there are exactly $N_{p,n}(q)$
vectors $a\in C_q$ for which
\[
ka\pmod q\in\mathcal B_{p,n}(q).
\]
Summing over all admissible values of $k$,
we obtain
\[
|\mathcal P|
=
\frac{q-1}{2}N_{p,n}(q).
\]
Together with
\eqref{eq:bad-pair-lower-bound}, this gives
\[
(q-1)^n
\leq
\frac{q-1}{2}N_{p,n}(q),
\]
and therefore
\[
N_{p,n}(q)\geq2(q-1)^{n-1},
\]
contrary to \eqref{eq:prime-index-condition}.

Thus there exists $a\in C_q$ such that
\[
\sum_{j=1}^n\|ka_j\|_q^p>q^p
\]
for every $1\leq k\leq(q-1)/2$.
By the symmetry between $k$ and $q-k$,
the same inequality holds for all
$1\leq k\leq q-1$.

Since $q$ is prime and $a\in C_q$, we have
\[
\gcd(a_1,\ldots,a_n,q)=1.
\]
It follows from
Lemma~\ref{lem:admissibility-mod-q}
that $B_p^n$ is admissible with respect
to $\Lambda_a(q)$.

Moreover, the coset
$a/q+\mathbb Z^n$ has order exactly $q$
in $\Lambda_a(q)/\mathbb Z^n$.
Consequently,
\[
[\Lambda_a(q):\mathbb Z^n]=q,
\]
as required.
\end{proof}

The preceding lemma reduces the existence of
admissible lattices with prime index to an
estimate for the number of bad residue vectors.
In the next section, we use an exact count of
ordered candidate vectors to establish the
leading asymptotic scale of the lower bound.
We then further improve this lower bound by
returning to the candidate set $C_q$ and
estimating intersections among the corner
regions whose union describes the set of
bad residue vectors.
\section{Lower Bounds from Prime Indices}
\label{sec:prime}

We use the ordered candidate count in
\cite[p.~212, (8)]{CusickWolfskill1988}, keeping its full
leading term when we choose the prime index.

Let $q$ be an odd prime satisfying $q\geq 2n+1$.
Consider the set of candidate vectors
\[
\mathcal A_q
=
\left\{
(a_1,\ldots,a_n)\in\mathbb Z^n
\;\middle|\;
1\leq a_1<\cdots<a_n\leq\frac{q-1}{2}
\right\}.
\]
Its cardinality is
\[
|\mathcal A_q|
=
\binom{(q-1)/2}{n}
=
\frac{q^n}{2^n n!}
\prod_{j=0}^{n-1}
\left(1-\frac{2j+1}{q}\right).
\]
Define
\begin{equation}\label{eq:prime-F}
F_n(q)
=
\prod_{j=0}^{n-1}
\left(1-\frac{2j+1}{q}\right).
\end{equation}
Then
\begin{equation}\label{eq:prime-A}
|\mathcal A_q|
=
\frac{q^n}{2^n n!}F_n(q).
\end{equation}

For each integer
$1\leq k\leq(q-1)/2$, let
\[
B_k
=
\left\{
a\in\mathcal A_q
\;\middle|\;
\sum_{j=1}^n\|ka_j\|_q^p\leq q^p
\right\}.
\]

Since $q$ is an odd prime, the map
$a\mapsto\|ka\|_q$ induces a permutation of
$\{1,\ldots,(q-1)/2\}$.
Applying this permutation coordinatewise
and arranging the resulting coordinates
in increasing order gives a bijection
of $\mathcal A_q$ onto itself.
Consequently, $|B_k|=|B_1|$.

We now use the counting estimate of
Cusick and Wolfskill
\cite[Lemma~3]{CusickWolfskill1988},
for which we give a short geometric argument.
For every positive integer vector $z$
satisfying $\sum_{j=1}^nz_j^p\leq q^p$,
the unit cube
\[
\prod_{j=1}^n[z_j-1,z_j]
\]
lies in the nonnegative orthant of the
$\ell_p$ ball of radius $q$.
The interiors of these cubes are pairwise
disjoint.
Moreover, each vector in $B_1$ has
$n!$ distinct coordinate permutations,
and different vectors in $B_1$ give
disjoint sets of such permutations.
Comparing volumes, we obtain
$n!|B_1|\leq q^nV_{p,n}$.
Hence

\begin{equation}\label{eq:prime-CW-bound}
|B_k|
\leq
\frac{q^nV_{p,n}}{n!},
\qquad
V_{p,n}
=
\frac{\Gamma(1+1/p)^n}{\Gamma(1+n/p)}.
\end{equation}
We use this estimate to obtain the following
sufficient condition.

\begin{lemma}[A sufficient condition using ordered candidates]
\label{lem:prime-sufficient}
Let $p\geq1$, and let $q$ be an odd prime
satisfying $q\geq2n+1$.
If
\begin{equation}\label{eq:prime-sufficient}
q-1
<
\frac{2^{1-n}\Gamma(1+n/p)}
{\Gamma(1+1/p)^n}F_n(q),
\end{equation}
then there exists an admissible cyclic
extension lattice of index exactly $q$.
\end{lemma}

\begin{proof}
By \eqref{eq:prime-CW-bound},
\[
\begin{aligned}
\left|
\bigcup_{k=1}^{(q-1)/2}B_k
\right|
&\leq
\sum_{k=1}^{(q-1)/2}|B_k|\\
&\leq
\frac{(q-1)q^nV_{p,n}}{2\cdot n!}.
\end{aligned}
\]
On the other hand, \eqref{eq:prime-A} gives
\[
|\mathcal A_q|
=
\frac{q^n}{2^n n!}F_n(q).
\]
The hypothesis of the lemma implies that
\[
\frac{(q-1)q^nV_{p,n}}{2\cdot n!}
<
\frac{q^n}{2^n n!}F_n(q)
=
|\mathcal A_q|.
\]
Hence there exists a vector
\[
a\in
\mathcal A_q
\setminus
\bigcup_{k=1}^{(q-1)/2}B_k.
\]
For this vector,
\[
\sum_{j=1}^n\|ka_j\|_q^p>q^p
\]
holds for every
$1\leq k\leq(q-1)/2$.

Since $q$ is prime and $a\in\mathcal A_q$, we have
\[
\gcd(a_1,\ldots,a_n,q)=1.
\]
By the symmetry between $k$ and $q-k$,
the preceding inequality holds for all
$1\leq k\leq q-1$.

It follows from
Lemma~\ref{lem:admissibility-mod-q}
that $B_p^n$ is admissible with respect
to $\Lambda_a(q)$.
Moreover, since the coset
$a/q+\mathbb Z^n$ has order exactly $q$
in $\Lambda_a(q)/\mathbb Z^n$, we have
\[
[\Lambda_a(q):\mathbb Z^n]=q,
\]
as required.
\end{proof}

To analyze the sufficient condition in the
preceding lemma as $n\to\infty$, we first
estimate the factor $F_n(q)$.

\begin{lemma}
\label{lem:prime-F}
Let $q=q(n)$ be a sequence of integers
satisfying $q\geq4n$.
Then
\begin{equation}\label{eq:prime-F-expansion}
\log F_n(q)
=
-\frac{n^2}{q}
-\frac{4n^3-n}{6q^2}
+O\left(\frac{n^4}{q^3}\right).
\end{equation}
In particular, if
\[
\frac{q}{n^2}\longrightarrow\infty,
\]
then
\begin{equation}\label{eq:prime-F-limit}
F_n(q)=1-o(1).
\end{equation}
\end{lemma}

\begin{proof}
Since $q\geq4n$, we have
\[
0<
\frac{2j+1}{q}
<
\frac12
\]
for every $0\leq j\leq n-1$.
We may therefore use the Taylor expansion
\[
\log(1-x)
=
-x-\frac{x^2}{2}+O(x^3),
\]
where the remainder estimate holds uniformly
for $0\leq x\leq1/2$.

It follows from \eqref{eq:prime-F} that
\[
\begin{aligned}
\log F_n(q)
={}&
-\frac1q\sum_{j=0}^{n-1}(2j+1)\\
&-\frac1{2q^2}
\sum_{j=0}^{n-1}(2j+1)^2\\
&+
O\left(
\frac1{q^3}
\sum_{j=0}^{n-1}(2j+1)^3
\right).
\end{aligned}
\]

Using the identities
\[
\sum_{j=0}^{n-1}(2j+1)=n^2,
\]
and
\[
\sum_{j=0}^{n-1}(2j+1)^2
=
\frac{4n^3-n}{3},
\]
together with
\[
\sum_{j=0}^{n-1}(2j+1)^3
=
O(n^4),
\]
we obtain \eqref{eq:prime-F-expansion}.

If $q/n^2\to\infty$, the right-hand side
of \eqref{eq:prime-F-expansion} tends to zero.
Thus $\log F_n(q)\to0$, and consequently
$F_n(q)\to1$.
This proves \eqref{eq:prime-F-limit}.
\end{proof}

Recall that
\begin{equation}\label{eq:prime-U}
U_{p,n}
=
\frac{2^{1-n}\Gamma(1+n/p)}
{\Gamma(1+1/p)^n}.
\end{equation}
Then \eqref{eq:prime-sufficient} becomes
\begin{equation}\label{eq:prime-sufficient-U}
q-1<U_{p,n}F_n(q).
\end{equation}

For each fixed real number $p\geq1$,
Stirling's formula gives
\begin{equation}\label{eq:prime-U-growth}
\log U_{p,n}
=
\frac np\log n+O_p(n).
\end{equation}
Here and throughout the paper,
the subscript $p$ in the notation
$O_p(\cdot)$ indicates that the implied
constant may depend on the fixed parameter $p$.

In particular,
\[
\frac{U_{p,n}}{n^2}\longrightarrow\infty.
\]
Hence Lemma~\ref{lem:prime-F} applies
when $q$ is of the same order as $U_{p,n}$,
allowing us to use the sufficient condition
\eqref{eq:prime-sufficient-U}
at the required scale.

We now obtain the main result of this section.

\begin{theorem}[Leading asymptotic lower bound]
\label{thm:prime-main}
Let $p\geq1$ be fixed.
Then, as $n\to\infty$,
\begin{equation}\label{eq:prime-main}
M_p(n)
\geq
(1-o(1))
\frac{2^{1-n}\Gamma(1+n/p)}
{\Gamma(1+1/p)^n}.
\end{equation}
More precisely, for every fixed
$0<\varepsilon<1$ and all sufficiently
large $n$, there exists an odd prime $q$
and an admissible cyclic extension lattice
of index exactly $q$ such that
\[
q>(1-\varepsilon)U_{p,n}.
\]
\end{theorem}

\begin{proof}
Fix $0<\varepsilon<1$.
By \eqref{eq:prime-U-growth},
we have $U_{p,n}\to\infty$.
The prime number theorem implies that,
for all sufficiently large $n$,
there exists a prime $q$ in the interval
\[
\left(
(1-\varepsilon)U_{p,n},
(1-\varepsilon/2)U_{p,n}
\right).
\]
Thus
\begin{equation}\label{eq:prime-q-choice}
(1-\varepsilon)U_{p,n}
<
q
<
(1-\varepsilon/2)U_{p,n}.
\end{equation}

It follows from \eqref{eq:prime-U-growth}
and \eqref{eq:prime-q-choice} that
\[
\frac{q}{n^2}\longrightarrow\infty.
\]
By Lemma~\ref{lem:prime-F},
we therefore have $F_n(q)\to1$.
In particular, for all sufficiently large $n$,
\[
F_n(q)>1-\frac{\varepsilon}{4}.
\]
Combining this with
\eqref{eq:prime-q-choice}, we obtain
\[
\frac{q-1}{U_{p,n}}
<
\frac{q}{U_{p,n}}
<
1-\frac{\varepsilon}{2}
<
F_n(q).
\]
Consequently,
\[
q-1<U_{p,n}F_n(q).
\]

By Lemma~\ref{lem:prime-sufficient},
there exists an admissible cyclic
extension lattice of index exactly $q$.
Hence
\[
M_p(n)\geq q>(1-\varepsilon)U_{p,n}.
\]
Since $\varepsilon$ may be chosen
arbitrarily in $(0,1)$,
the assertion follows.
\end{proof}

\medskip

\noindent\textbf{Remark.}
Cusick and Wolfskill
\cite[Theorem~2]{CusickWolfskill1988}
obtained the general lower bound
\[
M_p(n)\geq\frac{1}{2^{n+1}V_{p,n}}
\]
for every fixed $p\geq1$ and all sufficiently
large $n$. The leading scale $U_{p,n}$
in the preceding theorem is four times
that of their general bound.

The two factors of two can be seen directly in
\cite[p.~212, (7)--(8)]{CusickWolfskill1988}.
The intermediate estimate in (8) already gives
$F_n(q)\geq1-n^2/q$. At the scale $q\asymp U_{p,n}$ this tends
to $1$, whereas the final estimate there uses $1/2$.
The prime number theorem then allows a prime arbitrarily close
in relative terms to the resulting threshold, recovering the
second factor lost in the use of Bertrand's postulate.

For $p=1$, Cusick and Wolfskill
\cite[Theorem~1]{CusickWolfskill1988}
had already established the stronger
special lower bound
\[
M_1(n)\geq\frac{n!}{2^n}.
\]
Since
\[
U_{1,n}=\frac{n!}{2^{n-1}},
\]
the preceding theorem improves the
leading scale of this special bound
by a factor of two.
However, Moshchevitin \cite{Mosh1993}
subsequently obtained the same leading
scale $U_{1,n}$ together with a positive
exponentially small correction term.
Thus, for $p=1$, the preceding theorem
alone does not improve upon
Moshchevitin's bound.

We next use the larger candidate set $C_q$ to refine the
estimate for a single multiplier.

\section{Overlap Estimates and the First Correction Term}
\label{sec:overlap}

In the preceding section, we proved that,
for every fixed $p\geq1$,
\[
M_p(n)\geq(1-o(1))U_{p,n},
\qquad
U_{p,n}=
\frac{2^{1-n}\Gamma(1+n/p)}
{\Gamma(1+1/p)^n}.
\]
Here we work with $C_q=\{1,\ldots,q-1\}^n$.
Lemma~\ref{lem:prime-index-existence} still uses a union bound
over multipliers. The improvement comes from estimating overlaps
\emph{within} $\mathcal B_{p,n}(q)$, the bad set for one
multiplier. Its pieces correspond to the vertices of $[0,q]^n$.

Throughout this section, $p\geq1$ is fixed
and $n$ is sufficiently large.
All asymptotic estimates are understood
as $n\to\infty$, with implied constants
allowed to depend on $p$.

Let $q$ be an odd prime.
Recall that
\[
C_q=\{1,\ldots,q-1\}^n,
\]
and
\[
\mathcal B_{p,n}(q)
=
\left\{
b\in C_q
\;\middle|\;
\sum_{j=1}^n\|b_j\|_q^p\leq q^p
\right\},
\qquad
N_{p,n}(q)=|\mathcal B_{p,n}(q)|.
\]
By Lemma~\ref{lem:prime-index-existence}, the inequality
\[
N_{p,n}(q)<2(q-1)^{n-1}
\]
guarantees the existence of an admissible
cyclic extension lattice of index $q$.

For every real number $r>0$ and each
$\varepsilon=(\varepsilon_1,\ldots,\varepsilon_n)
\in\{0,1\}^n$, define the corner region
\[
C_\varepsilon(r)
=
\left\{
x\in[0,r]^n
\;\middle|\;
\sum_{j=1}^n|x_j-r\varepsilon_j|^p\leq r^p
\right\}.
\]
For the odd prime $q$ under consideration, put
\[
A_\varepsilon(q)
=
C_\varepsilon(q)\cap C_q.
\]
Since
\[
\min_{\varepsilon\in\{0,1\}^n}
\sum_{j=1}^n|b_j-q\varepsilon_j|^p
=
\sum_{j=1}^n\|b_j\|_q^p,
\]
we have the exact identity
\begin{equation}\label{eq:overlap-union}
\mathcal B_{p,n}(q)
=
\bigcup_{\varepsilon\in\{0,1\}^n}
A_\varepsilon(q).
\end{equation}
Each corner region has volume $q^nV_{p,n}$,
where
\[
V_{p,n}
=
\frac{\Gamma(1+1/p)^n}
{\Gamma(1+n/p)}.
\]
We shall estimate the cardinality of
this union by obtaining lattice-point
bounds for the corner regions and
their intersections.

\medskip

\noindent\textbf{Intersections of adjacent corner regions.}

We first consider the two adjacent vertices
$0$ and $e_1$ of the unit cube.
Let
\[
I_{p,n}
=
\operatorname{vol}
\bigl(C_0(1)\cap C_{e_1}(1)\bigr).
\]
A point $x\in[0,1]^n$ belongs to this
intersection if and only if
\[
x_1^p+\sum_{j=2}^n x_j^p\leq1,
\qquad
(1-x_1)^p+\sum_{j=2}^n x_j^p\leq1.
\]
For $0\leq x_1\leq1/2$, we have
$(1-x_1)^p\geq x_1^p$.
Thus the second inequality gives the
stronger restriction on the cross-section,
namely
\[
\sum_{j=2}^nx_j^p
\leq1-(1-x_1)^p.
\]
By symmetry about $x_1=1/2$, it follows that
\begin{equation}\label{eq:overlap-edge-integral}
I_{p,n}
=
2V_{p,n-1}
\int_0^{1/2}
\left[1-(1-t)^p\right]^{(n-1)/p}\,dt.
\end{equation}

\begin{lemma}[Asymptotic volume of an adjacent intersection]
\label{lem:overlap-edge}
Let $p\geq1$ be fixed, and put
\[
c_p=1-2^{-p},
\qquad
\rho_p=c_p^{1/p}.
\]
Then, as $n\to\infty$,
\begin{equation}\label{eq:overlap-edge-asymptotic}
\frac{I_{p,n}}{V_{p,n}}
\sim
\frac{2^pc_p^{1-1/p}}
{p^{1/p}\Gamma(1+1/p)}
n^{1/p-1}\rho_p^n.
\end{equation}
\end{lemma}

\begin{proof}
Let
\[
f(t)=1-(1-t)^p,
\qquad
g(t)=\log f(t),
\qquad 0<t\leq\frac12.
\]
The function $f$ is strictly increasing
on $[0,1/2]$, and
\[
f(1/2)=c_p,
\qquad
g'(1/2)=\frac{p2^{1-p}}{c_p}.
\]

With the substitution
$s=n(1/2-t)$, we obtain
\[
\begin{aligned}
&\int_0^{1/2}f(t)^{(n-1)/p}\,dt\\
&\quad=
\frac{c_p^{(n-1)/p}}{n}
\int_0^{n/2}
\exp\left\{
\frac{n-1}{p}
\left[
g\left(\frac12-\frac{s}{n}\right)
-g\left(\frac12\right)
\right]
\right\}\,ds.
\end{aligned}
\]

We extend the integrand by zero for
$s\geq n/2$, so that it is defined on
the fixed interval $[0,\infty)$.

For each fixed $s\geq0$,
differentiability of $g$ at $1/2$ gives
\[
\begin{aligned}
&\lim_{n\to\infty}
\frac{n-1}{p}
\left[
g\left(\frac12-\frac{s}{n}\right)
-g\left(\frac12\right)
\right]\\
&\qquad=
-\frac{g'(1/2)}{p}s
=
-\frac{2^{1-p}}{c_p}s.
\end{aligned}
\]

On the other hand, since $p\geq1$,
we have $f'>0$ and $f''\leq0$ on
$(0,1/2]$.

Consequently, $g=\log f$ is concave
on this interval.
Hence, for $0\leq s<n/2$,

\[
g\left(\frac12-\frac{s}{n}\right)
-g\left(\frac12\right)
\leq
-\frac{s}{n}g'(1/2).
\]
For $n\geq2$, the integrand is therefore
bounded above by
\[
\exp\left(-\frac{2^{-p}}{c_p}s\right),
\]
which is integrable on $[0,\infty)$.

The dominated convergence theorem now yields
\[
\begin{aligned}
&\lim_{n\to\infty}
\int_0^{n/2}
\exp\left\{
\frac{n-1}{p}
\left[
g\left(\frac12-\frac{s}{n}\right)
-g\left(\frac12\right)
\right]
\right\}\,ds\\
&\qquad=
\int_0^\infty
\exp\left(-\frac{2^{1-p}}{c_p}s\right)\,ds\\
&\qquad=
2^{p-1}c_p.
\end{aligned}
\]
It follows that
\begin{equation}\label{eq:overlap-laplace}
2\int_0^{1/2}
\left[1-(1-t)^p\right]^{(n-1)/p}\,dt
\sim
\frac{2^p}{n}
c_p^{(n-1)/p+1}.
\end{equation}

Furthermore, the standard asymptotic
formula for ratios of Gamma functions gives
\[
\begin{aligned}
\frac{V_{p,n-1}}{V_{p,n}}
&=
\frac{\Gamma(1+n/p)}
{\Gamma(1+(n-1)/p)\Gamma(1+1/p)}\\
&\sim
\frac{(n/p)^{1/p}}{\Gamma(1+1/p)}.
\end{aligned}
\]
Combining this with
\eqref{eq:overlap-edge-integral}
and \eqref{eq:overlap-laplace}, and using
$c_p^{n/p}=\rho_p^n$, we obtain
\eqref{eq:overlap-edge-asymptotic}.
\end{proof}

The $n$-dimensional cube has
$n2^{n-1}$ edges.
Thus the ratio of the sum of all
adjacent-pair intersection volumes
to the sum of the single-corner volumes is
\[
\frac{n2^{n-1}I_{p,n}}
{2^nV_{p,n}}
=
\frac{nI_{p,n}}{2V_{p,n}}.
\]
By Lemma~\ref{lem:overlap-edge},
this ratio is asymptotic to
\[
K_pn^{1/p}\rho_p^n,
\]
where
\[
K_p
=
\frac{2^{p-1}(1-2^{-p})^{1-1/p}}
{p^{1/p}\Gamma(1+1/p)}.
\]
We therefore define
\begin{equation}\label{eq:overlap-delta}
\delta_{p,n}
=
K_pn^{1/p}\rho_p^n.
\end{equation}
Since $K_p>0$ and $0<\rho_p<1$,
\[
\delta_{p,n}>0,
\qquad
\delta_{p,n}\longrightarrow0
\quad(n\to\infty).
\]
This quantity will be the leading
relative correction in our lower bound.

\medskip

\noindent\textbf{Intersections of nonadjacent corner regions.}

For $\varepsilon,\varepsilon'\in\{0,1\}^n$,
let
\[
d_H(\varepsilon,\varepsilon')
=
\#\{j:\varepsilon_j\ne\varepsilon'_j\}
\]
denote their Hamming distance.
Two vertices are adjacent precisely
when their Hamming distance is $1$.

Suppose that two vertices have Hamming
distance $k$.
By permuting and reflecting coordinates,
we may assume that they are
\[
0
\quad\text{and}\quad
e^{(k)}
=
(\underbrace{1,\ldots,1}_{k},0,\ldots,0).
\]
Their corresponding unit corner regions
have intersection
\[
\begin{aligned}
&C_0(1)\cap C_{e^{(k)}}(1)\\
&=
\left\{
x\in[0,1]^n
\;\middle|\;
\begin{aligned}
&\sum_{j=1}^nx_j^p\leq1,\\
&\sum_{j=1}^k(1-x_j)^p
+\sum_{j=k+1}^nx_j^p\leq1
\end{aligned}
\right\}.
\end{aligned}
\]

For any point $x$ in this intersection,
the inequality
\[
t^p+(1-t)^p\geq2^{1-p}
\qquad(0\leq t\leq1)
\]
implies
\[
\begin{aligned}
\max\left\{
\sum_{j=1}^kx_j^p,\,
\sum_{j=1}^k(1-x_j)^p
\right\}
&\geq
\frac12\sum_{j=1}^k
\left[x_j^p+(1-x_j)^p\right]\\
&\geq\frac{k}{2^p}.
\end{aligned}
\]
Consequently,
\begin{equation}\label{eq:overlap-hamming}
\sum_{j=k+1}^nx_j^p
\leq1-\frac{k}{2^p}.
\end{equation}

If $k>2^p$, the right-hand side is
negative, so the two regions are disjoint.

If $k=2^p$ is an integer,
\eqref{eq:overlap-hamming} implies
\[
x_j=0,
\qquad k<j\leq n.
\]
In particular, when $n>k$, at least
one coordinate must vanish.
After scaling by $q$, such an intersection
therefore contains no point of
$C_q=\{1,\ldots,q-1\}^n$.
This conclusion does not require
the continuous intersection to consist
of a single point.

For $1\leq k<2^p$, put
\[
\rho_{p,k}
=
\left(1-\frac{k}{2^p}\right)^{1/p}.
\]
Then
\[
\rho_{p,1}=\rho_p,
\qquad
0<\rho_{p,k}<\rho_p
\quad(2\leq k<2^p).
\]
The strict inequality between these
exponential factors will allow us to
control the contribution of nonadjacent
intersections.

\medskip

\noindent\textbf{Lattice-point estimates for corner regions.}

We next establish upper bounds for
lattice points in individual corner regions
and lower bounds for lattice points in
intersections of adjacent regions.

\begin{lemma}[Lattice points in a positive orthant]
\label{lem:overlap-lattice-upper}
Let $m\geq1$ be an integer, $p\geq1$,
and $R>0$.
Then
\begin{equation}\label{eq:overlap-lattice-upper}
\#\left\{
z\in\mathbb Z_{\geq0}^m
\;\middle|\;
\sum_{j=1}^mz_j^p\leq R^p
\right\}
\leq
V_{p,m}(R+m^{1/p})^m.
\end{equation}
\end{lemma}

\begin{proof}
For each integer vector $z$ satisfying
the stated inequality, consider the
unit cube $z+[0,1]^m$.
The interiors of these cubes are disjoint.

For a vector $x=(x_1,\ldots,x_m)\in\mathbb R^m$,
we write
\[
\|x\|_p=
\left(\sum_{j=1}^m|x_j|^p\right)^{1/p}.
\]
If $y\in z+[0,1]^m$, the triangle
inequality for the $\ell_p$ norm gives

\[
\|y\|_p
\leq\|z\|_p+\|y-z\|_p
\leq R+m^{1/p}.
\]
Hence all these cubes lie in the
nonnegative-orthant part of the
$\ell_p$ ball of radius $R+m^{1/p}$.
Comparing volumes proves the lemma.
\end{proof}

We now consider primes $q$ at the
critical scale
\[
q\asymp U_{p,n}.
\]
More precisely, fix constants
$0<c\leq C<\infty$ and consider
\[
cU_{p,n}\leq q\leq CU_{p,n}.
\]
Throughout the following estimates at
this scale, uniformity in $q$ is understood
with respect to this fixed range.
The implied constants may depend on
$p,c,C$, but not on $n$ or $q$.

By \eqref{eq:prime-U-growth} and
the definition \eqref{eq:overlap-delta},
\[
\log U_{p,n}
=
\frac np\log n+O_p(n),
\]
whereas
\[
\log\delta_{p,n}
=
n\log\rho_p+O_p(\log n).
\]
It follows that, uniformly for
$q\asymp U_{p,n}$,
\begin{equation}\label{eq:overlap-scale-error}
\frac{n^{1+1/p}}{q}
=
o(\delta_{p,n}).
\end{equation}

Put
\[
S_1(q)
=
\sum_{\varepsilon\in\{0,1\}^n}
|A_\varepsilon(q)|.
\]
By Lemma~\ref{lem:overlap-lattice-upper},
the number of lattice points in each
corner region is at most
$V_{p,n}(q+n^{1/p})^n$.
Therefore,
\[
\begin{aligned}
S_1(q)
&\leq
2^nV_{p,n}(q+n^{1/p})^n\\
&=
2^nq^nV_{p,n}
\left(1+\frac{n^{1/p}}q\right)^n.
\end{aligned}
\]
Together with \eqref{eq:overlap-scale-error},
this yields
\begin{equation}\label{eq:overlap-S1}
S_1(q)
\leq
2^nq^nV_{p,n}
[1+o(\delta_{p,n})].
\end{equation}

For intersections of adjacent corner
regions, we need a lower bound instead.

Define the lens
\[
\mathcal L_{p,n}(q)
=
\left\{
x\in[0,q]^n
\;\middle|\;
\|x\|_p\leq q,\quad
\|x-qe_1\|_p\leq q
\right\}.
\]
By scaling,
\[
\operatorname{vol}(\mathcal L_{p,n}(q))
=
q^nI_{p,n}.
\]
Let
\[
r_n=n^{1/p},
\qquad
R=q-r_n,
\]
and introduce the smaller lens
\[
\mathcal L^-_{p,n}(q)
=
\left\{
x\in[0,q]^n
\;\middle|\;
\|x\|_p\leq R,\quad
\|x-qe_1\|_p\leq R
\right\}.
\]

\begin{lemma}[A lower bound for lattice points in a lens]
\label{lem:overlap-lens}
Let $q$ be any integer with $q>2n^{1/p}$ and write
$C_q=\{1,\ldots,q-1\}^n$. Then
\begin{equation}\label{eq:overlap-lens-count}
\#\bigl(\mathcal L_{p,n}(q)\cap C_q\bigr)
\geq
\operatorname{vol}(\mathcal L^-_{p,n}(q)).
\end{equation}
Moreover, uniformly for $q\asymp U_{p,n}$,
\begin{equation}\label{eq:overlap-lens-volume}
\operatorname{vol}(\mathcal L^-_{p,n}(q))
=
q^nI_{p,n}
\left[
1+O_p\left(\frac{n^{1+1/p}}q\right)
\right].
\end{equation}
\end{lemma}

\begin{proof}
For $x\in\mathcal L^-_{p,n}(q)$ set
\[
 z_1=\lfloor x_1+1/2\rfloor,\qquad
 z_j=\lceil x_j\rceil\quad(2\leq j\leq n).
\]

Since
\[
\|x\|_p\leq R,
\qquad
\|x-qe_1\|_p\leq R,
\]
we have
\[
r_n\leq x_1\leq q-r_n.
\]
As $r_n\geq1$, this implies
$1\leq z_1\leq q-1$.

For $j\geq2$, we have
\[
0\leq x_j\leq R\leq q-1.
\]
Off the null set $\bigcup_{j=2}^n\{x:x_j=0\}$, we therefore
have $1\leq z_j\leq q-1$ for all $j$, so $z\in C_q$.

The rounding error satisfies
\[
\|z-x\|_p^p
\leq2^{-p}+(n-1)<n.
\]
Consequently,
\[
\|z-x\|_p<r_n.
\]
By the triangle inequality,
\[
\|z\|_p
\leq\|x\|_p+\|z-x\|_p<q,
\]
and similarly,
\[
\|z-qe_1\|_p
\leq\|x-qe_1\|_p+\|z-x\|_p<q.
\]
Hence
\[
z\in \mathcal L_{p,n}(q)\cap C_q.
\]

The fibre of any such $z$ is measurable, being the intersection
of the contracted lens with the half-open box
\[
 [z_1-1/2,z_1+1/2)\times\prod_{j=2}^n(z_j-1,z_j].
\]
These fibres are disjoint and each has volume at most $1$.
They cover the contracted lens up to the null set above. Hence
\[
\operatorname{vol}(\mathcal L^-_{p,n}(q))
\leq
\#\bigl(\mathcal L_{p,n}(q)\cap C_q\bigr),
\]
which proves \eqref{eq:overlap-lens-count}.

We now prove \eqref{eq:overlap-lens-volume}.
By symmetry about the hyperplane
$x_1=q/2$,
\[
\operatorname{vol}(\mathcal L^-_{p,n}(q))
=
2V_{p,n-1}
\int_{q/2}^{R}
(R^p-t^p)^{(n-1)/p}\,dt.
\]
Substituting $t=Ry$, we get
\begin{equation}\label{eq:overlap-lens-integral}
\operatorname{vol}(\mathcal L^-_{p,n}(q))
=
2V_{p,n-1}R^n
\int_{q/(2R)}^1
(1-y^p)^{(n-1)/p}\,dy.
\end{equation}
On the other hand,
\[
q^nI_{p,n}
=
2V_{p,n-1}q^n
\int_{1/2}^1
(1-y^p)^{(n-1)/p}\,dy.
\]

Put
\[
h=\frac{r_n}{q},
\qquad
a=\frac{q}{2R}
=\frac1{2(1-h)},
\]
and define
\[
G_{p,n}(t)
=
\int_t^1(1-y^p)^{(n-1)/p}\,dy.
\]
Since $q\asymp U_{p,n}$,
equation \eqref{eq:overlap-scale-error}
implies that
\[
nh=\frac{n^{1+1/p}}q\longrightarrow0.
\]
Thus, for all sufficiently large $n$,
\[
0<h<\frac12,
\qquad
0<a-\frac12
=
\frac{h}{2(1-h)}
\leq h.
\]

The function
\[
y\longmapsto(1-y^p)^{(n-1)/p}
\]
is decreasing on $[1/2,1]$.
Therefore,
\[
\begin{aligned}
0
&\leq G_{p,n}(1/2)-G_{p,n}(a)\\
&=
\int_{1/2}^{a}
(1-y^p)^{(n-1)/p}\,dy\\
&\leq
\left(a-\frac12\right)
(1-2^{-p})^{(n-1)/p}\\
&\leq h\,c_p^{(n-1)/p}.
\end{aligned}
\]

By \eqref{eq:overlap-laplace},
\[
G_{p,n}(1/2)
\sim
\frac{2^{p-1}}{n}
c_p^{(n-1)/p+1}.
\]
Hence there exists a constant $C_p>0$
such that, for all sufficiently large $n$,
\[
0\leq
\frac{G_{p,n}(1/2)-G_{p,n}(a)}{G_{p,n}(1/2)}
\leq C_pnh.
\]
It follows that
\[
\frac{G_{p,n}(a)}{G_{p,n}(1/2)}
=
1+O_p(nh).
\]

Furthermore, since $nh\to0$,
\[
\left(\frac Rq\right)^n
=
(1-h)^n
=
1+O(nh).
\]
Consequently,
\[
\begin{aligned}
\frac{\operatorname{vol}(\mathcal L^-_{p,n}(q))}
{q^nI_{p,n}}
&=
\left(\frac Rq\right)^n
\frac{G_{p,n}(a)}{G_{p,n}(1/2)}\\
&=
1+O_p(nh)\\
&=
1+O_p\left(\frac{n^{1+1/p}}q\right).
\end{aligned}
\]
This proves \eqref{eq:overlap-lens-volume}.
\end{proof}

Let $S_{2,\mathrm{edge}}(q)$ denote the sum
of $|A_\varepsilon(q)\cap A_{\varepsilon'}(q)|$
over all unordered pairs of adjacent vertices
$\{\varepsilon,\varepsilon'\}$ of the cube.
Coordinate permutations and the reflections $x_j\mapsto q-x_j$
preserve $C_q$ and carry every edge to the model edge.
Thus Lemma~\ref{lem:overlap-lens},
\eqref{eq:overlap-scale-error} and \eqref{eq:overlap-edge-asymptotic}
give, for some constant $b_p>0$ and all sufficiently large $n$,
\begin{equation}\label{eq:overlap-S2-edge}
\begin{aligned}
S_{2,\mathrm{edge}}(q)
&\geq
n2^{n-1}q^nI_{p,n}
\left[
1-b_p\frac{n^{1+1/p}}q
\right]\\
&=
2^nq^nV_{p,n}
[\delta_{p,n}+o(\delta_{p,n})].
\end{aligned}
\end{equation}

\medskip

\noindent\textbf{Higher-order intersections.}

In order to retain the leading contribution
in \eqref{eq:overlap-S2-edge},
we must show that the total contribution
of triple intersections is of smaller order.

For two vertices at Hamming distance $k$,
let $P_k(q)$ denote the number of points
of $C_q$ in the intersection
of the corresponding corner regions.
By the symmetry of the cube under coordinate
permutations and reflections,
$P_k(q)$ depends only on $k$.

\begin{lemma}[Nonadjacent and triple intersections]
\label{lem:overlap-higher}
Let $p\geq1$ be fixed, and suppose
$q\asymp U_{p,n}$.
For every integer $k$ satisfying
$2\leq k<2^p$,
\begin{equation}\label{eq:overlap-pair-bound}
P_k(q)
=
O_{p,k}\left(
q^nV_{p,n}n^{k/p}\rho_{p,k}^n
\right),
\end{equation}
where
\[
\rho_{p,k}
=
\left(1-\frac{k}{2^p}\right)^{1/p}
<\rho_p.
\]

Moreover, let
\[
S_3(q)
=
\sum_{\substack{
\{\varepsilon,\varepsilon',\varepsilon''\}\\
\text{three distinct vertices}
}}
\left|
A_\varepsilon(q)\cap
A_{\varepsilon'}(q)\cap
A_{\varepsilon''}(q)
\right|.
\]
Then
\begin{equation}\label{eq:overlap-S3}
S_3(q)
=
o\left(
2^nq^nV_{p,n}\delta_{p,n}
\right).
\end{equation}
\end{lemma}

\begin{proof}
We first prove \eqref{eq:overlap-pair-bound}.
By \eqref{eq:overlap-hamming},
the first $k$ coordinates of an integer
point in the intersection each have
at most $q+1$ possible values, while
the remaining coordinates satisfy
\[
\sum_{j=k+1}^nx_j^p
\leq(q\rho_{p,k})^p.
\]
Applying Lemma~\ref{lem:overlap-lattice-upper},
we obtain
\[
P_k(q)
\leq
(q+1)^kV_{p,n-k}
\left(
q\rho_{p,k}+(n-k)^{1/p}
\right)^{n-k}.
\]

Since $p$ and $k$ are fixed,
the Gamma-function ratio gives
\[
\begin{aligned}
\frac{V_{p,n-k}}{V_{p,n}}
&=
\frac{\Gamma(1+n/p)}
{\Gamma(1+(n-k)/p)\Gamma(1+1/p)^k}\\
&=
O_{p,k}(n^{k/p}).
\end{aligned}
\]
Moreover, since $q\asymp U_{p,n}$,
\[
\frac{n^{1+1/p}}q\longrightarrow0.
\]
Consequently,
\[
\begin{aligned}
&\left(
q\rho_{p,k}+(n-k)^{1/p}
\right)^{n-k}\\
&\qquad=
(q\rho_{p,k})^{n-k}
\left(
1+\frac{(n-k)^{1/p}}
{q\rho_{p,k}}
\right)^{n-k}\\
&\qquad=
O_{p,k}\left(
q^{n-k}\rho_{p,k}^{n-k}
\right).
\end{aligned}
\]
Together with $(q+1)^k=O_k(q^k)$,
this proves \eqref{eq:overlap-pair-bound}.

We next estimate $S_3(q)$.
Among any three distinct vertices
of $\{0,1\}^n$, at least two have
Hamming distance at least $2$.
Indeed, three distinct vertices
cannot be pairwise adjacent.

If a triple intersection is nonempty,
the Hamming distance between any
two of its vertices is at most $2^p$.
Put
\[
D_p=\lfloor2^p\rfloor.
\]
For any fixed vertex, the number of
other vertices whose corresponding
regions can intersect its region is at most
\[
\sum_{j=0}^{D_p}\binom nj
=
O_p(n^{D_p}).
\]

For each nonempty triple intersection,
choose a pair of vertices at Hamming
distance $k\geq2$.
By \eqref{eq:overlap-hamming}
and the discussion of the case $k=2^p$,
only integers $k<2^p$ need be considered
when $n>D_p$ and the intersection
is restricted to $C_q$.

The number of unordered pairs of
vertices at Hamming distance $k$ is
\[
2^{n-1}\binom nk.
\]
For each such pair, there are at most
$O_p(n^{D_p})$ choices for the third
vertex that can give a nonempty
triple intersection. Counting a triple once for each of its
nonadjacent pairs can only increase the upper bound, since
the triple intersection is contained in each pair intersection.

It follows from
\eqref{eq:overlap-pair-bound}
that, for some constant $C_p>0$,
\[
S_3(q)
\leq
C_p
\sum_{\substack{k\in\mathbb Z\\2\leq k<2^p}}
2^nq^nV_{p,n}
n^{D_p+k+k/p}\rho_{p,k}^n.
\]

Dividing by
$2^nq^nV_{p,n}\delta_{p,n}$
and using
$\delta_{p,n}=K_pn^{1/p}\rho_p^n$,
we obtain
\[
\begin{aligned}
0
&\leq
\frac{S_3(q)}
{2^nq^nV_{p,n}\delta_{p,n}}\\
&\leq
\frac{C_p}{K_p}
\sum_{\substack{k\in\mathbb Z\\2\leq k<2^p}}
n^{D_p+k+(k-1)/p}
\left(\frac{\rho_{p,k}}{\rho_p}\right)^n.
\end{aligned}
\]
For each integer $k$ in the sum,
\[
0<\frac{\rho_{p,k}}{\rho_p}<1.
\]
Hence every summand tends to zero
as $n\to\infty$.
Since the number of terms depends
only on $p$, we conclude that
\[
\lim_{n\to\infty}
\frac{S_3(q)}
{2^nq^nV_{p,n}\delta_{p,n}}
=0.
\]
This proves \eqref{eq:overlap-S3}.

For $p=1$, the set of integers
$k$ satisfying $2\leq k<2^p$
is empty.
Thus, for all sufficiently large $n$,
no triple intersection contains
a point of $C_q$,
and $S_3(q)=0$.
\end{proof}

Let $S_2(q)$ denote the sum of the cardinalities
of all pairwise intersections
$A_\varepsilon(q)\cap A_{\varepsilon'}(q)$,
taken over unordered pairs of distinct vertices
$\{\varepsilon,\varepsilon'\}$. For all sufficiently large $n$, the
nonadjacent-pair contribution satisfies
\[
S_2(q)-S_{2,\mathrm{edge}}(q)
=
\sum_{\substack{k\in\mathbb Z\\2\leq k<2^p}}
2^{n-1}\binom nk P_k(q).
\]
By \eqref{eq:overlap-pair-bound} and the
definition of $\delta_{p,n}$, we obtain
\[
\begin{aligned}
&\frac{S_2(q)-S_{2,\mathrm{edge}}(q)}
{2^nq^nV_{p,n}\delta_{p,n}}\\
&\quad=
O_p\left(
\sum_{\substack{k\in\mathbb Z\\2\leq k<2^p}}
n^{k+(k-1)/p}
\left(\frac{\rho_{p,k}}{\rho_p}\right)^n
\right)\\
&\quad=o(1).
\end{aligned}
\]
Here the last estimate follows from
$\rho_{p,k}<\rho_p$ and the fact that
the number of summands depends only on $p$.
Consequently,
\[
S_2(q)-S_{2,\mathrm{edge}}(q)
=
o\left(
2^nq^nV_{p,n}\delta_{p,n}
\right).
\]

By Bonferroni's inequality,
\[
N_{p,n}(q)
\leq S_1(q)-S_2(q)+S_3(q).
\]
Since
\[
S_2(q)\geq S_{2,\mathrm{edge}}(q),
\]
we may combine the preceding estimates
to obtain the following proposition.

\begin{proposition}[The first correction in the bad-residue count]
\label{prop:overlap-bad}
Let $p\geq1$ be fixed.
For every fixed $0<c\leq C<\infty$,
as $n\to\infty$, uniformly for odd primes
$q$ satisfying
$cU_{p,n}\leq q\leq CU_{p,n}$,
we have
\begin{equation}\label{eq:overlap-bad-estimate}
N_{p,n}(q)
\leq
2^nq^nV_{p,n}
[1-\delta_{p,n}+o(\delta_{p,n})],
\end{equation}
where
\[
\delta_{p,n}
=
K_pn^{1/p}(1-2^{-p})^{n/p}.
\]
\end{proposition}

\medskip

\noindent\textbf{Choice of prime indices and the refined lower bound.}

By Lemma~\ref{lem:prime-index-existence},
an odd prime $q$ is the index of
an admissible cyclic extension lattice
whenever
\[
N_{p,n}(q)<2(q-1)^{n-1}.
\]
In view of Proposition~\ref{prop:overlap-bad},
it is therefore sufficient to choose
an odd prime $q\asymp U_{p,n}$ satisfying
\begin{equation}\label{eq:overlap-prime-condition}
\frac{q}{U_{p,n}}
[1-\delta_{p,n}+o(\delta_{p,n})]
<
\left(1-\frac1q\right)^{n-1},
\end{equation}
where the error term on the left
is taken from the uniform upper bound
in Proposition~\ref{prop:overlap-bad}.

By \eqref{eq:overlap-scale-error},
\[
\left(1-\frac1q\right)^{n-1}
=
1+o(\delta_{p,n})
\]
uniformly at the critical scale.
Thus the refined counting estimate
allows us to choose prime indices
slightly larger than $U_{p,n}$.
To retain the exact coefficient
of the correction term, we must
control the error introduced by
the choice of prime.

We use the following result of
Baker, Harman and Pintz~\cite[Theorem~1]{BHP2001}.

\begin{lemma}[Baker--Harman--Pintz]
\label{lem:overlap-BHP}
There exists a constant $X_0>0$
such that, for every $X\geq X_0$,
the interval
\[
[X-X^{0.525},X]
\]
contains at least one prime.
\end{lemma}

By \eqref{eq:prime-U-growth}
and \eqref{eq:overlap-delta},
\[
\log U_{p,n}
=
\frac np\log n+O_p(n),
\]
and
\[
\log\delta_{p,n}
=
n\log\rho_p+O_p(\log n).
\]
Consequently,
\begin{equation}\label{eq:overlap-prime-error}
U_{p,n}^{-0.475}
=
o(\delta_{p,n}).
\end{equation}
Thus the relative length of the
short prime interval at scale
$X\asymp U_{p,n}$ is negligible
compared with $\delta_{p,n}$.

\begin{theorem}[Lower bound with the first correction term]
\label{thm:overlap-main}
For every fixed real number $p\geq1$,
the maximal index of admissible
$\ell_p$ balls satisfies
\begin{equation}\label{eq:overlap-main}
M_p(n)
\geq
U_{p,n}
\left[
1+K_pn^{1/p}(1-2^{-p})^{n/p}
+o\left(n^{1/p}(1-2^{-p})^{n/p}\right)
\right]
\end{equation}
as $n\to\infty$, where
\[
U_{p,n}
=
\frac{2^{1-n}\Gamma(1+n/p)}
{\Gamma(1+1/p)^n},
\]
and
\[
K_p
=
\frac{2^{p-1}(1-2^{-p})^{1-1/p}}
{p^{1/p}\Gamma(1+1/p)}.
\]

More precisely, for every sufficiently
large $n$, there exists an odd prime
$q_n$ such that $B_p^n$ is admissible
with respect to a cyclic extension lattice
of index exactly $q_n$, and
\[
q_n
=
U_{p,n}
[1+\delta_{p,n}+o(\delta_{p,n})]
\qquad (n\to\infty).
\]

\end{theorem}

\begin{proof}
Write
\[
U=U_{p,n},
\qquad
\delta=\delta_{p,n}.
\]
By the uniform estimate in
Proposition~\ref{prop:overlap-bad},
there exists a positive sequence
$\xi_n\to0$ such that, for all
sufficiently large $n$ and every
odd prime $q$ satisfying
$U/2\leq q\leq2U$,
\[
N_{p,n}(q)
\leq
2^nq^nV_{p,n}(1-\delta+\xi_n\delta).
\]

By \eqref{eq:overlap-scale-error},
\eqref{eq:overlap-prime-error},
and $\delta\to0$,
we may choose a positive sequence
$\eta_n\to0$ such that
\[
\xi_n=o(\eta_n),
\qquad
\delta=o(\eta_n),
\]
and
\[
\frac{n}{U\delta}=o(\eta_n),
\qquad
\frac{U^{-0.475}}{\delta}=o(\eta_n).
\]
For example, take $\eta_n$ to be the square root of the maximum
of $\xi_n$, $\delta$, $n/(U\delta)$ and $U^{-0.475}/\delta$.
Set
\[
X_n
=
U[1+(1-4\eta_n)\delta].
\]

By Lemma~\ref{lem:overlap-BHP},
for all sufficiently large $n$
there exists an odd prime $q_n$
such that
\[
X_n-X_n^{0.525}
\leq q_n\leq X_n.
\]
Since $X_n\asymp U$,
\[
\frac{X_n-q_n}{U}
=
O(U^{-0.475})
=
o(\eta_n\delta).
\]
It follows that
\[
\frac{q_n}{U}
=
1+\delta+o(\delta).
\]

In particular $U/2\leq q_n\leq2U$ for all sufficiently large
$n$, so the uniform counting estimate applies. Since $q_n\leq X_n$,
\[
\begin{aligned}
&\frac{q_n}{U}
(1-\delta+\xi_n\delta)\\
&\quad\leq
[1+(1-4\eta_n)\delta]
[1-\delta+\xi_n\delta]\\
&\quad=
1+(\xi_n-4\eta_n)\delta+O(\delta^2)\\
&\quad\leq
1-2\eta_n\delta
\end{aligned}
\]
for all sufficiently large $n$.

Moreover, $q_n\asymp U$, and hence
\[
\begin{aligned}
\left(1-\frac1{q_n}\right)^{n-1}
&\geq
1-\frac{n-1}{q_n}\\
&=
1-o(\eta_n\delta).
\end{aligned}
\]
Therefore,
\[
\frac{q_n}{U}
(1-\delta+\xi_n\delta)
<
\left(1-\frac1{q_n}\right)^{n-1}
\]
for all sufficiently large $n$.
Together with
Proposition~\ref{prop:overlap-bad},
this implies
\[
N_{p,n}(q_n)
<
2(q_n-1)^{n-1}.
\]

By Lemma~\ref{lem:prime-index-existence},
there exists an admissible
cyclic extension lattice
of index exactly $q_n$.
Consequently,
\[
M_p(n)
\geq q_n
=
U_{p,n}
[1+\delta_{p,n}+o(\delta_{p,n})].
\]
Substituting \eqref{eq:overlap-delta}
proves \eqref{eq:overlap-main}.
\end{proof}

\medskip

\noindent\textbf{Remark.}
For $p=1$, we have
\[
\rho_1=\frac12,
\qquad
K_1=1,
\qquad
U_{1,n}=\frac{n!}{2^{n-1}}.
\]
Thus Theorem~\ref{thm:overlap-main} gives
\begin{equation}\label{eq:overlap-p1}
M_1(n)
\geq
\frac{n!}{2^{n-1}}
\left[
1+\frac{n}{2^n}
+o\left(\frac{n}{2^n}\right)
\right].
\end{equation}

Moshchevitin~\cite[p.~32, Theorem and
Corollary~1]{Mosh1993} proved that,
for every fixed $\varepsilon>0$ and all
sufficiently large $n$,
\[
M_1(n)\geq
\frac{n!}{2^{n-1}}
\left[1+(2+\varepsilon)^{-n}\right].
\]
The correction term $n2^{-n}$ in
\eqref{eq:overlap-p1} is asymptotically
larger than the correction explicitly
stated in Moshchevitin's theorem.

However, Moshchevitin~\cite[p.~30,
Lemma~1]{Mosh1993} also established
the exact counting identity
\[
N_{1,n}(q)
=
2^n\binom{q}{n}
-
n2^n\binom{(q+1)/2}{n}
\]
for odd $q$ and $n\geq3$. Indeed, put $m=(q-1)/2$.
Each positive magnitude at most $m$ has two signs. Of the
$\binom qn$ positive integer tuples of sum at most $q$, those
with a specified entry exceeding $m$ are counted by
$\binom{q-m}{n}$, by subtracting $m$ from that entry.
Two entries cannot both exceed $m$.

Uniformly for $q\asymp U_{1,n}$ and $v=q$ or $(q+1)/2$,
\[
 \binom vn=\frac{v^n}{n!}\bigl[1+O(n^2/q)\bigr],
\]
since $0\leq1-\prod_{j=0}^{n-1}(1-j/v)\leq\sum_{j=0}^{n-1}j/v$.
Also $(1+1/q)^n=1+O(n/q)$ and $n^2/q=o(n2^{-n})$
by \eqref{eq:overlap-scale-error}. Thus
\[
N_{1,n}(q)
=
\frac{2^nq^n}{n!}
\left[
1-n2^{-n}+o(n2^{-n})
\right].
\]
Applying Lemma~\ref{lem:overlap-BHP} with the same choice of
$X_n$ as in the proof above, now with $\delta=n2^{-n}$,
gives \eqref{eq:overlap-p1} directly from this count.

The preceding theorem extends this overlap
correction to every fixed $p>1$, providing
an explicit coefficient and exponential
decay factor.

The refined lower bound above is obtained
by selecting suitable prime indices.
The counting argument relies on the
permutation property of multiplication
modulo a prime. For composite indices,
nonzero multipliers need not be invertible,
and the corresponding bad sets must be
classified according to the greatest common
divisors of the multipliers and the modulus.
This will be the subject of
Section~\ref{sec:composite-indices}.

\section{Refined Sufficient Conditions for Composite Indices}
\label{sec:composite-indices}

In Sections~\ref{sec:prime} and
\ref{sec:overlap}, we established asymptotic lower bounds for the maximal index of admissible $\ell_p$ balls by considering prime indices. We now investigate the realizability of composite indices. The main difficulty is that, for a composite modulus, multiplication by a nonzero residue need not be invertible. Consequently, the counting argument used for prime indices cannot be applied directly. We overcome this difficulty by classifying the multipliers according to their greatest common divisors with the modulus. In the octahedron case, Moshchevitin \cite{Mosh1995} stated a sufficient condition for the existence of admissible octahedra of prescribed composite index. We extend this condition to general $\ell_p$ balls and obtain a further refinement through an exact count of primitive residue vectors.

Throughout this section, we assume that $n\geq 2$ and $p\geq 1$.

Let $u\geq 2$ be an integer. We define the set of primitive candidate vectors modulo $u$ by
\[
T_n(u)
=
\left\{
a=(a_1,\ldots,a_n)\in\{1,\ldots,u\}^n:
\gcd(a_1,\ldots,a_n,u)=1
\right\}.
\]
Here, the integer $u$ is used as the representative of the zero residue class modulo $u$. For every $a\in T_n(u)$, consider the cyclic extension lattice
\[
\Lambda_a(u)
=
\mathbb Z^n+\mathbb Z\frac{a}{u}.
\]
By the primitivity condition on $a$, we have
\[
[\Lambda_a(u):\mathbb Z^n]=u.
\]

By M\"obius inversion,
\begin{equation}
\begin{aligned}
|T_n(u)|
&=
\sum_{h\mid u}\mu(h)
\left(\frac{u}{h}\right)^n\\
&=
u^n\prod_{\ell\mid u}(1-\ell^{-n}),
\end{aligned}
\label{eq:primitive-candidate-count}
\end{equation}
where $\mu$ denotes the M\"obius function and the product is taken over the distinct prime divisors $\ell$ of $u$. We write
\[
J_n(u)=|T_n(u)|,
\]
so that $J_n$ is the Jordan totient function of order $n$.

For $1\leq k\leq u-1$, define
\begin{equation}
B_k(u)
=
\left\{
a\in T_n(u):
\sum_{j=1}^n
\left\|\frac{ka_j}{u}\right\|^p
\leq 1
\right\}.
\label{eq:composite-bad-set}
\end{equation}
By the admissibility criterion for cyclic extension lattices, the unit $\ell_p$ ball $B_p^n$ is admissible with respect to $\Lambda_a(u)$ if and only if
\[
a\notin\bigcup_{k=1}^{u-1}B_k(u).
\]
Thus, to establish the existence of an admissible cyclic extension lattice of index $u$, it suffices to prove
\begin{equation}
\left|
\bigcup_{k=1}^{u-1}B_k(u)
\right|
<J_n(u).
\label{eq:composite-union-condition}
\end{equation}

We first determine the cardinality of an individual bad set. Fix $1\leq k\leq u-1$, and put
\[
g=\gcd(k,u),
\qquad
d=\frac{u}{g},
\qquad
k'=\frac{k}{g}.
\]
Then $d\mid u$, $d>1$, and $\gcd(k',d)=1$. For every coordinate $a_j$, we have
\[
\left\|\frac{ka_j}{u}\right\|
=
\left\|\frac{k'a_j}{d}\right\|
=
\frac{\|k'a_j\|_d}{d},
\]
where $\|m\|_d$ denotes the least absolute value of an integer congruent to $m$ modulo $d$. Hence, for $a\in T_n(u)$, the condition $a\in B_k(u)$ is equivalent to
\begin{equation}
\sum_{j=1}^n\|k'a_j\|_d^p\leq d^p.
\label{eq:reduced-bad-condition}
\end{equation}

For a fixed divisor $d\mid u$ with $d>1$, the multipliers $k\in\{1,\ldots,u-1\}$ satisfying
\[
\frac{u}{\gcd(k,u)}=d
\]
are precisely those of the form
\[
k=\frac{u}{d}k',
\qquad
1\leq k'\leq d-1,
\qquad
\gcd(k',d)=1.
\]
There are exactly $\varphi(d)$ such multipliers, where $\varphi$ denotes Euler's totient function. We shall use this classification to group the bad sets according to their reduced denominators.

The first step is to count the primitive lifts of a fixed primitive residue vector modulo $d$.

\begin{lemma}[Counting primitive lifts]
\label{lem:primitive-lifts}
Let $u\geq 2$ and let $d\mid u$ with $d>1$. For every $b\in T_n(d)$, we have
\begin{equation}
\begin{aligned}
&\#\left\{
a\in T_n(u):
a\equiv b\pmod d
\right\}\\
&\qquad=
\left(\frac{u}{d}\right)^n
\prod_{\substack{\ell\mid u\\\ell\nmid d}}
(1-\ell^{-n})
=
\frac{J_n(u)}{J_n(d)},
\end{aligned}
\label{eq:primitive-lift-count}
\end{equation}
where the product is taken over the distinct prime divisors $\ell$ of $u$ that do not divide $d$.
\end{lemma}

\begin{proof}
Fix $b\in T_n(d)$. If $\ell$ is a prime divisor of $d$, then at least one coordinate of $b$ is not divisible by $\ell$. Consequently, every vector $a$ satisfying $a\equiv b\pmod d$ automatically satisfies the required primitivity condition at every prime divisor of $d$.

It remains to exclude the common prime divisors of the coordinates of $a$ that divide $u$ but do not divide $d$. Put
\[
Q=\prod_{\substack{\ell\mid u\\\ell\nmid d}}\ell,
\]
where the product runs over distinct primes. For every divisor $h\mid Q$, we have $\gcd(h,d)=1$ and $hd\mid u$.

By the Chinese remainder theorem, the simultaneous congruences
\[
a_j\equiv b_j\pmod d,
\qquad
a_j\equiv 0\pmod h
\]
determine a unique residue class modulo $hd$. There are therefore exactly $u/(hd)$ integers $a_j\in\{1,\ldots,u\}$ satisfying these congruences. Since the coordinates may be chosen independently, the number of vectors satisfying
\[
a\equiv b\pmod d,
\qquad
h\mid a_j\quad(1\leq j\leq n)
\]
is $(u/(hd))^n$.

Applying M\"obius inversion, we obtain
\[
\begin{aligned}
&\#\left\{
a\in T_n(u):a\equiv b\pmod d
\right\}\\
&\qquad=
\sum_{h\mid Q}
\mu(h)\left(\frac{u}{hd}\right)^n\\
&\qquad=
\left(\frac{u}{d}\right)^n
\prod_{\ell\mid Q}(1-\ell^{-n}).
\end{aligned}
\]
By \eqref{eq:primitive-candidate-count}, the last expression equals $J_n(u)/J_n(d)$. This proves \eqref{eq:primitive-lift-count}.
\end{proof}

In particular, reduction modulo $d$ maps $T_n(u)$ onto $T_n(d)$, and every primitive residue vector modulo $d$ has the same number of primitive lifts modulo $u$.

To exploit this uniformity, we introduce a convenient system of representatives. For an integer $d\geq 1$, put
\[
\mathcal Q_d
=
\mathbb Z^n\cap
\left(-\frac d2,\frac d2\right]^n.
\]
Define
\begin{equation}
R_{p,n}(d)
=
\#\left\{
z\in\mathcal Q_d:
\sum_{j=1}^n|z_j|^p\leq d^p
\right\},
\label{eq:truncated-residue-count}
\end{equation}
and, for $d\geq 2$, define
\begin{equation}
R_{p,n}^{*}(d)
=
\#\left\{
\begin{array}{l}
z\in\mathcal Q_d:
\gcd(z_1,\ldots,z_n,d)=1,\\[1mm]
\displaystyle
\sum_{j=1}^n|z_j|^p\leq d^p
\end{array}
\right\}.
\label{eq:primitive-residue-count}
\end{equation}
The set $\mathcal Q_d$ contains exactly one representative of each residue vector modulo $d$. In particular, the use of a half-open interval ensures uniqueness also when $d$ is even.

The uniform lifting property now gives an exact formula for the cardinality of each bad set.

\begin{lemma}[Exact counting of bad sets]
\label{lem:exact-bad-set-count}
Let $u\geq 2$ and $1\leq k\leq u-1$. Put
\[
d=\frac{u}{\gcd(k,u)}.
\]
Then
\begin{equation}
|B_k(u)|
=
\frac{J_n(u)}{J_n(d)}R_{p,n}^{*}(d).
\label{eq:exact-bad-set-count}
\end{equation}
In particular,
\begin{equation}
\frac{|B_k(u)|}{J_n(u)}
=
\frac{R_{p,n}^{*}(d)}{J_n(d)}.
\label{eq:normalized-bad-set-count}
\end{equation}
\end{lemma}

\begin{proof}
Write $g=\gcd(k,u)$ and $k'=k/g$. By \eqref{eq:reduced-bad-condition}, for $a\in T_n(u)$ the condition $a\in B_k(u)$ is equivalent to
\[
\sum_{j=1}^n\|k'a_j\|_d^p\leq d^p.
\]
Since $d\mid u$, reduction modulo $d$ sends every vector in $T_n(u)$ to a primitive residue vector modulo $d$. Moreover, $\gcd(k',d)=1$, so multiplication by $k'$ induces a permutation of the primitive residue vectors modulo $d$.

For each residue class $b\in\mathbb Z/d\mathbb Z$,
let $\sigma_d(b)$ be its unique integer
representative in $(-d/2,d/2]$.
We interpret $\|b\|_d$ as $\|m\|_d$ for
any integer representative $m$ of $b$,
which is independent of the choice of $m$.
Then
\[
|\sigma_d(b)|=\|b\|_d.
\]

Furthermore, since $\sigma_d(b)\equiv b\pmod d$, the coordinatewise representative map preserves the condition of primitivity modulo $d$.

It follows that the number of primitive residue vectors modulo $d$ satisfying
\[
\sum_{j=1}^n\|k'b_j\|_d^p\leq d^p
\]
is exactly $R_{p,n}^{*}(d)$. By Lemma~\ref{lem:primitive-lifts}, each such residue vector has exactly $J_n(u)/J_n(d)$ primitive lifts modulo $u$. Therefore
\[
|B_k(u)|
=
\frac{J_n(u)}{J_n(d)}R_{p,n}^{*}(d).
\]
Dividing by $J_n(u)$ gives \eqref{eq:normalized-bad-set-count}.
\end{proof}

Thus the proportion of primitive candidate vectors belonging to a given bad set depends only on the reduced denominator $d=u/\gcd(k,u)$, and not on the particular multiplier $k$. This observation allows us to estimate the union in \eqref{eq:composite-union-condition} more efficiently than by treating all multipliers separately.

Indeed, the bad sets possess an additional symmetry. For every $1\leq k\leq u-1$, we have
\[
\left\|\frac{(u-k)a_j}{u}\right\|
=
\left\|\frac{ka_j}{u}\right\|,
\]
and hence
\begin{equation}
B_{u-k}(u)=B_k(u).
\label{eq:composite-bad-set-symmetry}
\end{equation}
Furthermore, $\gcd(k,u)=\gcd(u-k,u)$, so the two multipliers in each pair have the same reduced denominator.

The involution $k\mapsto u-k$ has no fixed
point when $u$ is odd. When $u$ is even, its
unique fixed point is $k=u/2$, which
corresponds to the reduced denominator $d=2$.

For each divisor $d>2$ of $u$, the
$\varphi(d)$ multipliers having reduced
denominator $d$ form $\varphi(d)/2$ pairs
under this involution. By
\eqref{eq:composite-bad-set-symmetry},
the two multipliers in each pair define
the same bad set. Thus, one representative
multiplier from each pair suffices when
estimating the union of the bad sets.
Different pairs may nevertheless define
the same bad set, which causes no difficulty
for the union bound. The multiplier
corresponding to $d=2$, when it exists,
is counted only once.

Accordingly, for $d\geq 2$, put
\[
c(d)=
\begin{cases}
1,&d=2,\\[1mm]
\varphi(d)/2,&d>2.
\end{cases}
\]
Define
\begin{equation}
\mathcal C_{p,n}(u)
=
\sum_{\substack{d\mid u\\d>1}}
c(d)\frac{R_{p,n}^{*}(d)}{J_n(d)}.
\label{eq:refined-composite-criterion}
\end{equation}

We can now state the main sufficient condition for composite indices.

\begin{theorem}[A refined sufficient condition for composite indices]
\label{thm:refined-composite-indices}
Let $n\geq 2$, $p\geq 1$, and $u\geq 2$. If
\begin{equation}
\mathcal C_{p,n}(u)<1,
\label{eq:refined-composite-condition}
\end{equation}
then there exists $a\in T_n(u)$ such that $B_p^n$ is admissible with respect to the cyclic extension lattice
\[
\Lambda_a(u)
=
\mathbb Z^n+\mathbb Z\frac{a}{u},
\]
and
\[
[\Lambda_a(u):\mathbb Z^n]=u.
\]
\end{theorem}

\begin{proof}
For a fixed divisor $d\mid u$ with $d>2$, there are exactly $\varphi(d)$ multipliers having reduced denominator $d$. By \eqref{eq:composite-bad-set-symmetry}, these multipliers can be partitioned into $\varphi(d)/2$ pairs, each pair giving the same bad set. If $2\mid u$, the reduced denominator $d=2$ corresponds to the single multiplier $k=u/2$. Thus, after identifying the pairs under the involution \(k\mapsto u-k\), it suffices to consider \(c(d)\) representative multipliers for each reduced denominator \(d\).

Applying Lemma~\ref{lem:exact-bad-set-count} and the union bound, we obtain
\[
\begin{aligned}
\left|
\bigcup_{k=1}^{u-1}B_k(u)
\right|
&\leq
\sum_{\substack{d\mid u\\d>1}}
c(d)\frac{J_n(u)}{J_n(d)}
R_{p,n}^{*}(d)\\
&=
J_n(u)\mathcal C_{p,n}(u).
\end{aligned}
\]
Under the hypothesis \eqref{eq:refined-composite-condition}, the last expression is strictly smaller than $J_n(u)$. Hence there exists
\[
a\in T_n(u)\setminus
\bigcup_{k=1}^{u-1}B_k(u).
\]
By the admissibility criterion for cyclic extension lattices, $B_p^n$ is admissible with respect to $\Lambda_a(u)$. Finally, since $a\in T_n(u)$, the quotient group $\Lambda_a(u)/\mathbb Z^n$ is cyclic of order $u$.
\end{proof}

Theorem~\ref{thm:refined-composite-indices} is based on the exact cardinality of each individual bad set, together with the symmetry between opposite multipliers. It does not, however, take intersections between distinct bad sets into account. Consequently, condition \eqref{eq:refined-composite-condition} is sufficient but is not asserted to be necessary. We next compare this condition with the one stated by Moshchevitin in the octahedron case.

For $d\geq 2$, define the full integer-point count
\begin{equation}
L_{p,n}(d)
=
\#\left\{
z\in\mathbb Z^n:
\sum_{j=1}^n|z_j|^p\leq d^p
\right\},
\label{eq:full-ball-integer-count}
\end{equation}
and put
\begin{equation}
S_{p,n}(u)
=
\sum_{\substack{d\mid u\\d>1}}
\varphi(d)
\left(\frac{u}{d}\right)^n
L_{p,n}(d).
\label{eq:moshchevitin-sum}
\end{equation}
In the notation of Moshchevitin's original
statement~\cite[Russian ed., pp.~559--560,
Section~2.A(2)]{Mosh1995},
the integer-point count $N_n(d)$ in the $\ell_1$ ball
of radius $d$ is precisely $L_{1,n}(d)$.
His quantity $T_n(u)$, which denotes the number of
primitive candidate vectors, equals $|T_n(u)|=J_n(u)$
in our notation. Writing $h$ for a proper positive divisor of
$u$ and setting $d=u/h$, we have
\[
 \sum_{\substack{h\mid u\\h<u}}\varphi(u/h)h^n L_{1,n}(u/h)
 = \sum_{\substack{d\mid u\\d>1}}\varphi(d)(u/d)^n L_{1,n}(d).
\]
Thus the condition in the octahedron case takes the form
\begin{equation}
S_{1,n}(u)<2J_n(u).
\label{eq:moshchevitin-original-condition}
\end{equation}

We now examine the contribution of the reduced denominator $d=2$, which requires special attention because its corresponding multiplier is fixed under the involution $k\mapsto u-k$. Put
\[
D_{p,n}=\min\{n,\lfloor 2^p\rfloor\}.
\]
Since
\[
(-1,1]\cap\mathbb Z=\{0,1\},
\]
a primitive residue vector modulo $2$ is counted by $R_{p,n}^{*}(2)$ if and only if the number of its nonzero coordinates belongs to $\{1,\ldots,D_{p,n}\}$. Consequently,
\begin{equation}
R_{p,n}^{*}(2)
=
\sum_{m=1}^{D_{p,n}}\binom nm.
\label{eq:primitive-count-mod-two}
\end{equation}
For even $u$, Lemma~\ref{lem:exact-bad-set-count} therefore yields
\begin{equation}
\frac{|B_{u/2}(u)|}{J_n(u)}
=
\frac{\displaystyle\sum_{m=1}^{D_{p,n}}\binom nm}
{2^n-1}.
\label{eq:self-paired-proportion}
\end{equation}
In particular, the proportion of primitive candidate vectors belonging to the self-paired bad set is independent of the even modulus $u$.

On the other hand, the full integer-point count at radius $2$ has the exact expression
\begin{equation}
L_{p,n}(2)
=
1+2n+
\sum_{m=1}^{D_{p,n}}2^m\binom nm.
\label{eq:integer-count-radius-two}
\end{equation}

Indeed, every integer vector in the
$\ell_p$ ball of radius $2$ is the zero
vector, has the form $\pm2e_j$, or has
all its nonzero coordinates equal to
$\pm1$. In the last case, the number
of nonzero coordinates cannot exceed
$D_{p,n}$.

We therefore introduce the quantities
\begin{equation}
A_{p,n}(u)
=
\begin{cases}
0,&2\nmid u,\\[1mm]
\displaystyle
\left(\frac u2\right)^n L_{p,n}(2),
&2\mid u,
\end{cases}
\label{eq:mod-two-upper-bound}
\end{equation}
and
\begin{equation}
E_{p,n}(u)
=
\begin{cases}
0,&2\nmid u,\\[1mm]
\displaystyle
\frac{J_n(u)}{2^n-1}
\sum_{m=1}^{D_{p,n}}\binom nm,
&2\mid u.
\end{cases}
\label{eq:self-paired-exact-count}
\end{equation}
Thus, for even $u$, $A_{p,n}(u)$ is the contribution of $d=2$ to the sum $S_{p,n}(u)$, whereas $E_{p,n}(u)=|B_{u/2}(u)|$ is the exact cardinality of the self-paired bad set.

For comparison, define the normalized expressions
\begin{equation}
\mathcal M_{p,n}(u)
=
\frac{S_{p,n}(u)}{2J_n(u)}
\label{eq:normalized-moshchevitin-criterion}
\end{equation}
and
\begin{equation}
\mathcal H_{p,n}(u)
=
\frac{S_{p,n}(u)-A_{p,n}(u)+2E_{p,n}(u)}
{2J_n(u)}.
\label{eq:intermediate-composite-criterion}
\end{equation}
The first expression corresponds to Moshchevitin's sufficient condition, while the second replaces the contribution of the reduced denominator $2$ by twice the exact cardinality of its self-paired bad set.

The following proposition establishes the precise relationship between these two expressions and the refined condition \eqref{eq:refined-composite-condition}.

\begin{proposition}[Comparison of the sufficient conditions]
\label{prop:composite-criterion-comparison}
For every $n\geq 2$, $p\geq 1$, and $u\geq 2$, we have
\begin{equation}
\mathcal C_{p,n}(u)
\leq
\mathcal H_{p,n}(u)
\leq
\mathcal M_{p,n}(u).
\label{eq:composite-criterion-hierarchy}
\end{equation}
The first inequality is strict whenever $u>2$. The second inequality is an equality for odd $u$ and is strict for even $u$.

Moreover, for every even $u$, we have
\begin{equation}
A_{p,n}(u)-2E_{p,n}(u)
\geq
\left(\frac u2\right)^n(n^2+n+1).
\label{eq:explicit-even-improvement}
\end{equation}
\end{proposition}

\begin{proof}
By the definition of $R_{p,n}^{*}(d)$, we have
\[
R_{p,n}^{*}(d)<L_{p,n}(d),
\qquad d\geq 2,
\]
where strictness follows, in particular, from the exclusion of the zero vector in the primitive residue count.

Furthermore, Lemma~\ref{lem:primitive-lifts} gives
\[
\frac{J_n(u)}{J_n(d)}
\leq
\left(\frac ud\right)^n
\]
for every divisor $d\mid u$ with $d>1$. Consequently,
\[
\frac{R_{p,n}^{*}(d)}{J_n(d)}
<
\frac{(u/d)^nL_{p,n}(d)}{J_n(u)}.
\]
For $d>2$, multiplication by $\varphi(d)/2$ gives a strict comparison between the corresponding contributions to $\mathcal C_{p,n}(u)$ and $\mathcal H_{p,n}(u)$.

If $u$ is even, the contributions of $d=2$ to these two expressions coincide, since
\[
\frac{E_{p,n}(u)}{J_n(u)}
=
\frac{R_{p,n}^{*}(2)}{J_n(2)}.
\]
Summing over the divisors of $u$ proves
\[
\mathcal C_{p,n}(u)\leq\mathcal H_{p,n}(u).
\]
When $u>2$, the divisor $d=u$ contributes a strict inequality.
For $u=2$ the only term is the common term with $d=2$, so
$\mathcal C_{p,n}(2)=\mathcal H_{p,n}(2)$.

It remains to compare $\mathcal H_{p,n}(u)$ and $\mathcal M_{p,n}(u)$. For odd $u$, we have $A_{p,n}(u)=E_{p,n}(u)=0$, so the two expressions are equal.

Suppose now that $u$ is even. Write $u=2r$ and put
\[
P_n(r)
=
\prod_{\substack{\ell\mid r\\\ell\ne2}}
(1-\ell^{-n}),
\]
where the product is taken over the distinct prime divisors of $r$ other than $2$. Then $0<P_n(r)\leq1$, and \eqref{eq:self-paired-exact-count}, together with the formula for $J_n(2r)$, gives
\[
E_{p,n}(2r)
=
r^nP_n(r)
\sum_{m=1}^{D_{p,n}}\binom nm.
\]
Using \eqref{eq:integer-count-radius-two}, we obtain
\[
\begin{aligned}
&A_{p,n}(2r)-2E_{p,n}(2r)\\
&\quad=
r^n\left[
1+2n+
\sum_{m=1}^{D_{p,n}}
(2^m-2P_n(r))\binom nm
\right].
\end{aligned}
\]
All terms in the sum are nonnegative. Moreover, since $n\geq2$ and $p\geq1$, we have $D_{p,n}\geq2$. Retaining the term corresponding to $m=2$, we find
\[
\begin{aligned}
A_{p,n}(2r)-2E_{p,n}(2r)
&\geq
r^n\left[
1+2n+2\binom n2
\right]\\
&=
r^n(n^2+n+1)>0.
\end{aligned}
\]
This proves \eqref{eq:explicit-even-improvement} and completes the proof.
\end{proof}

We can now recover Moshchevitin's sufficient condition in a form that applies to every $p\geq1$, while also obtaining a stronger condition for even indices.

\begin{corollary}[Extension of Moshchevitin's criterion]
\label{cor:moshchevitin-extension}
Let $n\geq2$, $p\geq1$, and $u\geq2$. Each of the conditions
\begin{equation}
S_{p,n}(u)-A_{p,n}(u)+2E_{p,n}(u)
<
2J_n(u)
\label{eq:even-refined-sufficient-condition}
\end{equation}
and
\begin{equation}
S_{p,n}(u)<2J_n(u)
\label{eq:extended-moshchevitin-condition}
\end{equation}
is sufficient for the existence of an admissible cyclic extension lattice of index exactly $u$.
\end{corollary}

\begin{proof}
Condition \eqref{eq:even-refined-sufficient-condition} is equivalent to $\mathcal H_{p,n}(u)<1$, while \eqref{eq:extended-moshchevitin-condition} is equivalent to $\mathcal M_{p,n}(u)<1$. By Proposition~\ref{prop:composite-criterion-comparison}, either condition implies $\mathcal C_{p,n}(u)<1$. The conclusion follows from Theorem~\ref{thm:refined-composite-indices}.
\end{proof}

For $p=1$, condition
\eqref{eq:extended-moshchevitin-condition}
recovers the sufficient condition stated by
Moshchevitin~\cite[Russian ed., pp.~559--560,
Section~2.A(2)]{Mosh1995}.
The proof applies to all integers $u\geq2$.
For even $u$, \eqref{eq:explicit-even-improvement} quantifies
the gain from treating $k=u/2$ separately. To evaluate the
further refinement in \eqref{eq:refined-composite-condition},
we need primitive residue counts at all reduced denominators.

For practical applications, it is useful to have explicit formulas for the primitive residue counts appearing in Theorem~\ref{thm:refined-composite-indices}. We first express these counts in terms of the unrestricted quantities $R_{p,n}(d)$.

\begin{proposition}[M\"obius inversion for primitive residue counts]
\label{prop:primitive-residue-inversion}
For every integer $d\geq2$ and every real $p\geq1$, we have
\begin{equation}
R_{p,n}^{*}(d)
=
\sum_{h\mid d}\mu(h)R_{p,n}(d/h),
\label{eq:primitive-residue-inversion}
\end{equation}
where $R_{p,n}(1)=1$.
\end{proposition}

\begin{proof}
For every $z\in\mathbb Z^n$, the indicator of the condition $\gcd(z_1,\ldots,z_n,d)=1$ is
\[
\sum_{\substack{h\mid d\\h\mid z_j\ (1\leq j\leq n)}}\mu(h).
\]
Applying this identity to \eqref{eq:primitive-residue-count}, we obtain
\[
\begin{aligned}
R_{p,n}^{*}(d)
&=
\sum_{h\mid d}\mu(h)
\#\left\{
\begin{array}{l}
z\in\mathcal Q_d:
h\mid z_j\quad(1\leq j\leq n),\\[1mm]
\displaystyle
\sum_{j=1}^n|z_j|^p\leq d^p
\end{array}
\right\}.
\end{aligned}
\]
For a fixed divisor $h\mid d$, write $z=hy$. Then $z\in\mathcal Q_d$ is equivalent to $y\in\mathcal Q_{d/h}$, and
\[
\sum_{j=1}^n|z_j|^p\leq d^p
\]
is equivalent to
\[
\sum_{j=1}^n|y_j|^p\leq(d/h)^p.
\]
Thus the corresponding cardinality is $R_{p,n}(d/h)$. This proves \eqref{eq:primitive-residue-inversion}.
\end{proof}

When $p$ is a positive integer, the quantities $R_{p,n}(d)$ can be computed by means of a generating function. Define
\[
F_{p,d}(x)
=
\begin{cases}
\displaystyle
1+2\sum_{j=1}^{(d-1)/2}x^{j^p},
&d\text{ odd},\\[3mm]
\displaystyle
1+2\sum_{j=1}^{d/2-1}x^{j^p}
+x^{(d/2)^p},
&d\text{ even}.
\end{cases}
\]
For each nonnegative integer $s$, the coefficient $[x^s]F_{p,d}(x)^n$ counts the vectors $z\in\mathcal Q_d$ satisfying
\[
\sum_{j=1}^n|z_j|^p=s.
\]
Consequently,
\begin{equation}
R_{p,n}(d)
=
[x^{d^p}]
\frac{F_{p,d}(x)^n}{1-x}.
\label{eq:residue-generating-function}
\end{equation}
Together with \eqref{eq:primitive-residue-inversion}, this gives an exact finite procedure for computing $R_{p,n}^{*}(d)$ whenever $p$ is a positive integer.

In the special case $p=1$, the full integer-point count \eqref{eq:full-ball-integer-count} also admits the elementary expression
\begin{equation}
L_{1,n}(d)
=
\sum_{j=0}^{\min\{n,d\}}
2^j\binom nj\binom dj.
\label{eq:crosspolytope-integer-count}
\end{equation}
Indeed, an integer vector with exactly $j$ nonzero coordinates can be chosen by first selecting its support in $\binom nj$ ways and then choosing the signs of its nonzero coordinates in $2^j$ ways. The number of positive integer $j$-tuples whose sum is at most $d$ is $\binom dj$. Summing over all possible support sizes gives \eqref{eq:crosspolytope-integer-count}.

The following examples illustrate that the refinements above can yield strictly stronger existence results, not merely smaller counting expressions. For $p=1$, the relevant quantities are displayed in Table~\ref{tab:composite-criterion-examples}.

\begin{table}[htbp]
\centering
\small
\begin{tabular}{c|r|r|r|r}
\hline
$(n,u)$
& $S$
& $S-A+2E$
& $2J\mathcal C$
& $2J$\\
\hline
$(5,4)$
& $3\,314$
& $2\,322$
& $1\,700$
& $1\,984$\\
$(6,8)$
& $673\,476$
& $497\,348$
& $397\,120$
& $516\,096$\\
$(7,45)$
& $792\,475\,328\,736$
& $792\,475\,328\,736$
& $663\,166\,552\,224$
& $746\,987\,625\,936$\\
\hline
\end{tabular}
\caption{Comparison of sufficient conditions for $p=1$,
where $S=S_{1,n}(u)$, $A=A_{1,n}(u)$,
$E=E_{1,n}(u)$, $J=J_n(u)$,
and $\mathcal C=\mathcal C_{1,n}(u)$.}
\label{tab:composite-criterion-examples}
\end{table}

All entries in Table~\ref{tab:composite-criterion-examples} are obtained from \eqref{eq:moshchevitin-sum}, \eqref{eq:mod-two-upper-bound}, \eqref{eq:self-paired-exact-count}, \eqref{eq:primitive-residue-inversion}, \eqref{eq:residue-generating-function} and \eqref{eq:crosspolytope-integer-count}.

For example, when $n=5$ and $u=4$, we have
\[
R_{1,5}^{*}(2)=15,
\qquad
J_5(2)=31.
\]
Moreover,
\[
F_{1,4}(x)=1+2x+x^2=(1+x)^2,
\]
and hence
\[
R_{1,5}(4)
=
\sum_{j=0}^4\binom{10}{j}
=
386.
\]
By \eqref{eq:primitive-residue-inversion},
\[
R_{1,5}^{*}(4)=386-16=370.
\]
Since $J_5(4)=992$, we obtain
\[
\mathcal C_{1,5}(4)
=
\frac{15}{31}+\frac{370}{992}
=
\frac{425}{496}<1.
\]
Thus Theorem~\ref{thm:refined-composite-indices} guarantees an admissible cyclic extension lattice of index $4$ in dimension $5$, although neither of the conditions in Corollary~\ref{cor:moshchevitin-extension} is satisfied.

For $(n,u)=(6,8)$, the intermediate condition
\eqref{eq:even-refined-sufficient-condition} succeeds where
\eqref{eq:extended-moshchevitin-condition} fails. For $(7,45)$,
the first two columns of counts agree because $u$ is odd.
Only the primitive count certifies existence in this example.
Failure of a sufficient condition leaves existence undecided.

We conclude this section by examining the asymptotic behaviour of the normalized primitive residue counts. This will also show that the refined sufficient condition applies to every fixed index once the dimension is sufficiently large.

\begin{proposition}[Asymptotic primitive residue counts]
\label{prop:primitive-residue-asymptotic}
Let $p\geq1$ and $d\geq2$ be fixed. Put
\[
D=\lfloor d^p\rfloor,\qquad
s_d=
\begin{cases}
1,&d=2,\\
2,&d\geq3.
\end{cases}
\]
Then, as $n\to\infty$,
\begin{equation}
R_{p,n}^{*}(d)
=
s_d^D\binom nD
+
O_{p,d}(n^{D-1}).
\label{eq:primitive-residue-asymptotic}
\end{equation}
Consequently,
\begin{equation}
\frac{R_{p,n}^{*}(d)}{J_n(d)}
=
\frac{s_d^D}{D!}
\frac{n^D}{d^n}
\left[1+O_{p,d}(n^{-1})\right].
\label{eq:normalized-residue-asymptotic}
\end{equation}
\end{proposition}

\begin{proof}
Every nonzero integer coordinate contributes at least $1$ to the sum $\sum_{j=1}^n|z_j|^p$. Thus every vector counted by $R_{p,n}^{*}(d)$ has at most $D$ nonzero coordinates.

Suppose that such a vector has exactly $D$ nonzero coordinates. If one of them has absolute value at least $2$, then
\[
\sum_{j=1}^n|z_j|^p
\geq D-1+2^p
\geq D+1
>d^p,
\]
which is impossible. Therefore all its nonzero coordinates have absolute value $1$. Such a vector is automatically primitive modulo $d$.

For $d=2$, the only nonzero representative of absolute value $1$ is $1$. For $d\geq3$, both $1$ and $-1$ belong to the representative interval. Hence the number of vectors counted by $R_{p,n}^{*}(d)$ with exactly $D$ nonzero coordinates is
\[
s_d^D\binom nD.
\]

The number of vectors in $\mathcal Q_d$ having fewer than $D$ nonzero coordinates is at most
\[
\sum_{m=0}^{D-1}\binom nm(d-1)^m
=
O_{p,d}(n^{D-1}).
\]
This proves \eqref{eq:primitive-residue-asymptotic}.

Finally, since
\[
\binom nD
=
\frac{n^D}{D!}
\left[1+O_D(n^{-1})\right]
\]
and
\[
J_n(d)
=
d^n\left[1+O_d(2^{-n})\right],
\]
we obtain \eqref{eq:normalized-residue-asymptotic}.
\end{proof}

By Lemma~\ref{lem:exact-bad-set-count}, the asymptotic formula \eqref{eq:normalized-residue-asymptotic} also describes the proportion $|B_k(u)|/J_n(u)$ whenever the reduced denominator $u/\gcd(k,u)=d$ is fixed. In particular, the estimate is uniform over all moduli $u$ and multipliers $k$ having this fixed reduced denominator.

For every even integer $u$, taking $d=2$ and putting $D=\lfloor2^p\rfloor$ gives
\begin{equation}
\frac{E_{p,n}(u)}{J_n(u)}
=
\frac{n^D}{D!\,2^n}
\left[1+O_p(n^{-1})\right]
\label{eq:self-paired-asymptotic}
\end{equation}
as $n\to\infty$, uniformly over even $u$.

We can also determine the leading contribution to $\mathcal C_{p,n}(u)$ when the index $u$ is fixed. This identifies the arithmetic feature of the modulus that governs the asymptotic behaviour of the refined criterion.

\begin{corollary}[Fixed indices]
\label{cor:fixed-index-asymptotic}
Let $p\geq1$ and $u\geq2$ be fixed, and let $\ell_0$ be the smallest prime divisor of $u$. Put $D_0=\lfloor\ell_0^p\rfloor$. Then, as $n\to\infty$,
\begin{equation}
\mathcal C_{p,n}(u)
\sim
c(\ell_0)
\frac{s_{\ell_0}^{D_0}}{D_0!}
\frac{n^{D_0}}{\ell_0^n}.
\label{eq:fixed-index-asymptotic}
\end{equation}
In particular, for all sufficiently large $n$, there exists an admissible cyclic extension lattice of index $u$.
\end{corollary}

\begin{proof}
The smallest divisor of $u$ greater than $1$ is $\ell_0$. For every divisor $d\mid u$ with $d>\ell_0$, Proposition~\ref{prop:primitive-residue-asymptotic} gives
\[
\frac{
c(d)R_{p,n}^{*}(d)/J_n(d)
}{
c(\ell_0)R_{p,n}^{*}(\ell_0)/J_n(\ell_0)
}
=
O_{p,u}\left(
n^{\lfloor d^p\rfloor-D_0}
\left(\frac{\ell_0}{d}\right)^n
\right).
\]
Since $\ell_0/d<1$, the last expression tends to zero.

There are only finitely many divisors of $u$. Consequently, the leading contribution to $\mathcal C_{p,n}(u)$ comes from the divisor $d=\ell_0$. Applying \eqref{eq:normalized-residue-asymptotic} with $d=\ell_0$ proves \eqref{eq:fixed-index-asymptotic}.

In particular, $\mathcal C_{p,n}(u)\to0$, so the existence assertion follows from Theorem~\ref{thm:refined-composite-indices}.
\end{proof}

For fixed even indices, the leading contribution in \eqref{eq:fixed-index-asymptotic} is therefore given by the self-paired multiplier corresponding to the reduced denominator $2$. For fixed odd indices, it is determined by the smallest odd prime divisor of the index.

For comparison, eventual existence alone follows by taking
$a=(1,\ldots,1)$. This vector is primitive modulo $u$, and for
$1\leq k<u$ we have
\[
 \sum_{j=1}^n\|ka_j\|_u^p=n\|k\|_u^p\geq n.
\]
Thus $n>u^p$ suffices by Lemma~\ref{lem:admissibility-mod-q}.
Corollary~\ref{cor:fixed-index-asymptotic} gives quantitative
information about the counting criterion itself, including its
dependence on the smallest prime divisor of $u$.

\section{Concluding Remarks and Further Questions}
\label{sec:conclusion}

For fixed $p\geq1$, the ordered candidates of
Section~\ref{sec:prime} and the prime number theorem give
\[
M_p(n)\geq
(1-o(1))
\frac{2^{1-n}\Gamma(1+n/p)}
{\Gamma(1+1/p)^n}.
\]
This improves the leading asymptotic scale
of the general lower bound of Cusick and Wolfskill
\cite{CusickWolfskill1988} by a factor of $4$.
In Section~\ref{sec:overlap} we used the full candidate set
$C_q$ and estimated overlaps among corner regions for one
multiplier. This gave the sharper lower bound
\begin{equation}\label{eq:conclusion-refined}
M_p(n)
\geq
U_{p,n}
\left[
1+K_pn^{1/p}\rho_p^n
+o\left(n^{1/p}\rho_p^n\right)
\right],
\end{equation}
where
\[
U_{p,n}
=
\frac{2^{1-n}\Gamma(1+n/p)}
{\Gamma(1+1/p)^n},
\qquad
\rho_p=(1-2^{-p})^{1/p},
\]
and
\[
K_p
=
\frac{2^{p-1}(1-2^{-p})^{1-1/p}}
{p^{1/p}\Gamma(1+1/p)}.
\]
In particular, when $p=1$, the correction
term in \eqref{eq:conclusion-refined}
is asymptotically larger than the correction
explicitly stated in Moshchevitin's theorem.
However, Moshchevitin's exact counting identity,
combined with a suitable short-prime-interval
estimate, also yields a lower bound with the
same first correction term.
For every fixed $p>1$, our result extends
this overlap correction beyond the octahedron
case, with an explicit coefficient and
exponential decay factor.

For prescribed indices, Theorem~\ref{thm:refined-composite-indices}
uses exact counts at each reduced denominator, with a single
term for $k=u/2$ when $u$ is even.
Table~\ref{tab:composite-criterion-examples} illustrates the gain
over the extension of Moshchevitin's criterion and its even-index
refinement. For fixed $u$, the smallest prime divisor determines
the leading term of $\mathcal C_{p,n}(u)$. This quantity bounds
the proportion of excluded primitive candidates from above.

It is natural to compare the refined lower
bound obtained above with the classical upper
bounds on the same asymptotic scale.
By Stirling's formula,
\[
\Gamma(1+n/p)
=
\sqrt{\frac{2\pi n}{p}}
\left(\frac{n}{pe}\right)^{n/p}
\left(1+O_p(n^{-1})\right).
\]
Applying this formula to
\eqref{eq:conclusion-refined}, we obtain
\begin{equation}\label{eq:conclusion-lower}
\liminf_{n\to\infty}
\frac{M_p(n)^{1/n}}{n^{1/p}}
\geq
\frac{1}{
2\Gamma(1+1/p)(pe)^{1/p}
}.
\end{equation}

On the other hand, classical upper bounds
for minima of sums of powers of linear forms,
due to Hlawka and Rankin, yield upper bounds
for $M_p(n)$.
To explain this connection, let
\[
\Gamma=A\mathbb Z^n\supseteq\mathbb Z^n
\]
be an admissible lattice in the standard
form described in the Introduction,
where $A\in\mathrm{GL}_n(\mathbb R)$,
and define
\[
\mu_p(A)
=
\min_{0\ne m\in\mathbb Z^n}
\|Am\|_p.
\]
Since
\[
B_p^n\cap\Gamma
=
\{0,\pm e_1,\ldots,\pm e_n\},
\]
we have
\[
\mu_p(A)=1,
\qquad
|\det A|
=
[\Gamma:\mathbb Z^n]^{-1}.
\]
Suppose that an estimate of the form
\[
\mu_p(A)
\leq
C_{p,n}|\det A|^{1/n}
\]
holds for every nonsingular real
$n\times n$ matrix $A$.
Applying it to the above admissible
lattice gives
\[
1
\leq
C_{p,n}
[\Gamma:\mathbb Z^n]^{-1/n},
\]
and hence
\[
[\Gamma:\mathbb Z^n]
\leq C_{p,n}^n.
\]
Consequently,
\[
M_p(n)\leq C_{p,n}^n.
\]

In the notation of \cite[eqs.~(15)--(17)]{CusickWolfskill1988},
the bounds of Hlawka and Rankin~\cite{Hlawka1948,RankinI,RankinIII}
allow $C_{p,n}=(1+o(1))n^{1/p}/B(p)$, where $B(p)$ is the
denominator in the corresponding case below. Hence
\begin{equation}\label{eq:conclusion-upper}
\limsup_{n\to\infty}
\frac{M_p(n)^{1/n}}{n^{1/p}}
\leq
\begin{cases}
\displaystyle
\frac{1}{
(3/2)^{1/p-1/2}\sqrt{\pi e}},
&1\leq p<2,\\[8pt]
\displaystyle
\frac{1}{
\Gamma(1+1/p)(2pe)^{1/p}},
&p\geq2.
\end{cases}
\end{equation}
The two expressions agree at $p=2$.

For certain values of $p$ near $1$,
Rankin obtained stronger estimates.
For $p=1$, Rankin's parameter $\alpha=1/p$ equals $1$.
Thus $\delta_0=0.6455$ lies in the range
$1/2\leq\delta\leq(1+\alpha)/3=2/3$ of
\cite[pp.~847--848, (15)]{RankinIII}. Equations~(13) and (16) there give
\[
M_1(n)
\leq
\left(\frac{n}{A_5(1,\delta_0)}\right)^n
(1+o(1))^n,
\]
where
\[
A_5(1,\delta)
=
\left(\frac{2-\delta}{1-\delta}\right)^{1-\delta}
\left(\frac{e}{\delta}\right)^\delta
\Gamma(1+\delta).
\]
By Stirling's formula, it follows that
\[
M_1(n)
\leq
n!(C_{\mathrm R}+o(1))^n,
\]
where
\[
C_{\mathrm R}
=
\frac{e}{A_5(1,\delta_0)}
=
0.7428391068\ldots.
\]

It follows from
\eqref{eq:conclusion-lower}
and \eqref{eq:conclusion-upper}
that, for every fixed $p\geq1$,
\[
\log M_p(n)
=
\frac np\log n+O_p(n).
\]
Thus the leading term in the
logarithmic growth of $M_p(n)$
is determined, but the available
bounds neither establish the existence
of the normalized limit nor determine
its value.
A natural question is whether
the limit
\begin{equation}\label{eq:conclusion-limit}
\lim_{n\to\infty}
\frac{M_p(n)^{1/n}}{n^{1/p}}
\end{equation}
exists and, if so, what its value is.
Further improvements in both upper
and lower bounds, particularly those
reducing the gap between the
exponential constants, may contribute
to resolving this question.

There is still room for improvement
in the sufficient condition for
composite indices.
Although Lemma~\ref{lem:exact-bad-set-count}
gives an exact formula for the cardinality
of each bad set within the primitive
candidate set, the proof of
Theorem~\ref{thm:refined-composite-indices}
estimates the union of these sets by
the union bound.
Consequently, possible intersections
among the bad sets remaining after
the symmetry pairing are not taken
into account, and the resulting
sufficient condition need not be optimal.

One possible direction is to obtain
more precise estimates for the
intersections of two or more bad sets,
taking into account the arithmetic
relations among the reduced multipliers.
In particular, reduced denominators
that are prime powers or products
of two distinct primes may provide
natural initial cases in which
such intersections can be studied
more explicitly.
Beginning with pairwise intersections,
one may seek sharper estimates
through inclusion-exclusion arguments.
It would be interesting to determine
whether these refinements yield
stronger sufficient conditions
and how closely the resulting conditions
reflect the actual realizability
of composite indices.

\section*{Acknowledgments}

\noindent
This work was supported by the National Natural Science Foundation of China
(Grant Nos.~12226006 and 12371350) and the National Key Research and
Development Program of China (Grant No.~2018YFA0704701).
The authors are grateful to Professor C.~Zong for his supervision and
helpful discussions. We also thank the anonymous reviewers for their
valuable comments and suggestions.

\subsection*{Conflict of Interest}
The authors declare that they have no conflict of interest.

\end{document}